\documentclass[11pt,a4paper]{amsart}

\usepackage{amsfonts,amssymb,amsmath,amsthm}
\usepackage{mathtools,esint}
\usepackage{lmodern}
\usepackage[noadjust]{cite}
\usepackage{enumitem}
\usepackage{xcolor}
\usepackage[plainpages=false,pdfpagelabels,backref=page]{hyperref}
\hypersetup{
 colorlinks=true,
 linkcolor={cyan!90!black},
 citecolor={magenta},
 urlcolor={green!40!black},
 pdftitle={A counterexample to the global L2 Dirichlet estimate
 for parabolic equations with symmetric coefficients},
 pdfauthor={Kaj Nystr\"om},
 pdfsubject={Parabolic measure, homogenization, and elliptic transmission problems}
}

\newtheorem{thm}{Theorem}[section]
\newtheorem{lem}[thm]{Lemma}
\newtheorem{prop}[thm]{Proposition}
\newtheorem{cor}[thm]{Corollary}

\theoremstyle{definition}

\newtheorem{rem}[thm]{Remark}
\numberwithin{equation}{section}

\newcommand{\R}{\mathbb R}
\newcommand{\cH}{\mathcal H}

\title[Failure of the global \(\mathrm L^2\) Dirichlet estimate]
{A counterexample to the global \(\mathrm L^2\) Dirichlet estimate\\
for parabolic equations with symmetric coefficients}
\author{Kaj Nystr\"om}
\address{Department of Mathematics, Uppsala University, Box 480\\
SE-751 06 Uppsala, Sweden}
\email{kaj.nystrom@math.uu.se}
\makeatletter
\@namedef{subjclassname@2020}{\textup{2020} Mathematics Subject Classification}
\makeatother
\date{}

\begin{document}

\begin{abstract}
We construct a real symmetric uniformly elliptic matrix \(A(x,t)\),
independent of \(\lambda\), smooth with all derivatives bounded, and
periodic in time, for which the parabolic measure of
\(\partial_t-\operatorname{div}_{\lambda,x}(A\nabla_{\lambda,x})\)
in the upper half-space belongs to
\(A_\infty(\mathrm dx\,\mathrm dt)\) but not to \(B_2(\mathrm dx\,\mathrm dt)\).
Thus the global \(\mathrm L^2\) Dirichlet estimate fails for solutions
represented by parabolic measure. For the construction we join two space--time periodic
travelling media whose prescribed correctors yield effective matrices
with a common symmetric part and opposite nonzero skew parts. These
drop out of the interior equations, but their jump enters the conormal
flux condition at the limiting interface. We show
that a global parabolic estimate would pass to this time-independent
limit and imply the corresponding elliptic estimate. After a change
of normal variable, the limiting elliptic problem is the transmission
example studied by Kenig, Koch, Pipher and Toro \cite{KKPT}, for which
the estimate fails.
\end{abstract}

\maketitle

\section{Introduction and statement of the main results}
\label{sec:introduction}
For real symmetric uniformly elliptic coefficients in the upper
half-space, independence of the transverse variable \(\lambda\)
suffices for the global elliptic \(\mathrm L^2\) Dirichlet estimate,
even when the coefficients are merely measurable in the tangential
variables. This follows from the Rellich argument of Jerison and
Kenig~\cite{JK1980,JK1981}, see also the introduction
to~\cite{KKPT}. For a time-dependent matrix \(A(x,t)\) satisfying
the same hypotheses, the elliptic operators obtained by freezing
\(t\) therefore satisfy this estimate for almost every \(t\), with
a constant independent of \(t\). It is therefore natural to ask whether the associated parabolic
operator also satisfy the global \(\mathrm L^2\) Dirichlet estimate.

We consider scalar parabolic operators of the form
\begin{equation}\label{eq:operator}
 \cH_A=\partial_t-\operatorname{div}_X\bigl(A(x,t)\nabla_X\bigr)
 \quad\text{in }\R^{n+2}_+
 =\{(\lambda,x,t)\in\R\times\R^n\times\R:\lambda>0\},
\end{equation}
where \(X=(\lambda,x)\) and \(A\) is a real, bounded, measurable,
uniformly elliptic matrix independent of the transverse variable
\(\lambda\). Under these assumptions, Auscher, Egert and the
author~\cite[Theorem~1.5]{AENDirichlet} proved that the associated
parabolic measure belongs to \(A_\infty(\mathrm dx\,\mathrm dt)\).
Its Poisson kernel therefore satisfies a scale-invariant reverse
H\"older estimate with some exponent \(q>1\), which yields solvability
of the \(\mathrm L^p\) Dirichlet problem for the conjugate exponent
\(p=q/(q-1)\). If \(A\) is also symmetric and independent of time,
one can take \(q=2\), and hence the \(\mathrm L^2\) Dirichlet problem
is solvable, see \cite[Theorem~1.3]{CastroNystromSande}, \cite{LitsgardNystrom}.

For time-dependent symmetric coefficients, a positive result assuming periodicity in all spatial variables \(X=(\lambda,x)\)
was obtained in~\cite[Theorem~1.4 and
Corollary~1.5]{Periodic}. There the coefficients may depend on \(\lambda\), provided they
converge to their boundary trace at a square-Dini rate as
\(\lambda\downarrow0\) and the trace is uniformly continuous in time
with values in \(\mathrm L^\infty_x\). Under these hypotheses the
Poisson kernel satisfies a global reverse H\"older estimate with
exponent two, and the \(\mathrm L^2\) Dirichlet problem is solvable.
No periodicity in time is required.

In this paper we show that without periodicity in \(x\), the global
estimate with exponent two can fail for a single symmetric matrix
independent of \(\lambda\), even when that matrix is smooth in \((x,t)\)
and periodic in time. The small-scale estimate of~\cite{Periodic}
applies to our coefficient. The failure occurs at large scales. A single tangential variable suffices for the
construction. In the following we therefore work in the upper half-plane
\(H=\{(\lambda,x)\in\R^2:\lambda>0\}\) and we identify the parabolic
boundary of \(H\times\R\) with \(\R_x\times\R_t\).

\subsection{Parabolic measure}

Let \(C=C(x,t)\) be a real, measurable \(2\times2\) matrix. We assume that
\(C\) is bounded and uniformly elliptic, in the sense that there are
constants \(0<\mu\leq\Lambda<\infty\) such that, for almost every $(x,t)\in\R_x\times\R_t$,
\begin{equation}\label{eq:eq1}
 C(x,t)\xi\cdot\xi\geq\mu|\xi|^2,
 \qquad |C(x,t)\xi|\leq\Lambda|\xi|
 \qquad\text{for every }\xi\in\R^2.
\end{equation}
For \(P\in H\times\R\), let \(\omega_C^P\) denote forward parabolic
measure for \(\cH_C=\partial_t-\operatorname{div}_X(C\nabla_X)\)
with pole at \(P\). The adjoint of \(\cH_C\) is
\(\cH_C^*=-\partial_t-\operatorname{div}_X(C^{\mathsf T}\nabla_X)\).
For \(f\in C_0(\R_x\times\R_t)\), the parabolic measure solution of
\(\cH_Cu=0\) in \(H\times\R\) with boundary data \(f\) is defined by
\begin{equation}\label{eq:eq2}
 u_f(P)=\iint_{\R_x\times\R_t} f\,\mathrm d\omega_C^P.
\end{equation}

Throughout the paper we use the conventions of~\cite{Periodic}. Put
\[
 \Delta_r(x,t)=(x-r,x+r)\times(t-r^2,t+r^2),
 \qquad A_r^+(x,t)=(4r,x,t+16r^2).
\]
For each surface cube \(\Delta_0=\Delta_{r_0}(x_0,t_0)\), fix the pole
\(P_0=A_{4r_0}^+(x_0,t_0)\). We say that
\(\omega_C\in A_\infty(\mathrm dx\,\mathrm dt)\) if, for every
\(\varepsilon>0\), there is a \(\delta>0\), independent of
\(\Delta_0\), such that
\[
 \frac{\omega_C^{P_0}(E)}{\omega_C^{P_0}(\Delta)}<\delta
 \quad\Longrightarrow\quad
 \frac{|E|}{|\Delta|}<\varepsilon
\]
for every surface cube \(\Delta\subseteq\Delta_0\) and every Borel set
\(E\subseteq\Delta\). Here \(|E|\) denotes boundary Lebesgue measure.
For \(1<p<\infty\), we write
\(\omega_C\in B_p(\mathrm dx\,\mathrm dt)\) if, for every \(\Delta_0\),
the measure \(\omega_C^{P_0}\) is absolutely continuous on \(\Delta_0\)
and its Poisson kernel \(k_C^{P_0}\) satisfies
\begin{equation}\label{eq:Bp}
 \left(\frac{1}{|\Delta|}
 \iint_\Delta (k_C^{P_0})^p\,\mathrm dx\,\mathrm dt\right)^{1/p}
 \leq \frac{C_p}{|\Delta|}
 \iint_\Delta k_C^{P_0}\,\mathrm dx\,\mathrm dt
 \qquad(\Delta\subseteq\Delta_0),
\end{equation}
with \(C_p\) independent of both cubes. Parabolic measure belongs to
\(A_\infty\) if and only if it belongs to \(B_p\) for some \(p>1\). The question discussed in this paper is whether symmetry of the coefficients
allows one to take \(p=2\). 

To state the corresponding Dirichlet estimate, fix an aperture \(h>0\) and define
\begin{equation}\label{eq:parabolic-cone}
 \Gamma_h(x,t)
 =\{(\lambda,y,s)\in H\times\R:
      |y-x|+|s-t|^{1/2}<h\lambda\},
\end{equation}
and 
\begin{equation}\label{eq:parabolic-cone+}
 N_*u(x,t)=\sup_{(\lambda,y,s)\in\Gamma_h(x,t)}|u(\lambda,y,s)|.
\end{equation}
If \eqref{eq:Bp} holds, then for continuous, compactly supported data
\(f\) the solution \(u_f\) represented by parabolic measure satisfies
\begin{equation}\label{eq:D2-}
 \|N_*u_f\|_{\mathrm L^{p'}(\R_x\times\R_t)}
 \leq C\|f\|_{\mathrm L^{p'}(\R_x\times\R_t)},
 \qquad p'={p}/{(p-1)}.
\end{equation}
The continuous-data estimate in~\cite[Theorem~6.2]{NystromDirichlet}
applies to the integral in \eqref{eq:eq2}. The discussion following
Definition~1.3 in~\cite{AENDirichlet} gives the half-space formulation
for real, possibly nonsymmetric coefficients. The constant may depend
on the fixed aperture \(h\).
Taking \(p=2\) in \eqref{eq:D2-}, we see that \(B_2\) implies the
\(\mathrm L^2\) Dirichlet estimate. Failure of this estimate for the
parabolic measure solution therefore rules out \(B_2\), without any appeal to uniqueness among
weak solutions with the same nontangential trace.

\subsection{The main result} In this paper we prove the following result.

\begin{thm}\label{thm:main}
There exists a real, symmetric, bounded, uniformly elliptic matrix
\(A=A(x,t)\), independent of \(\lambda\), for which
\[
 \omega_A\in A_\infty(\mathrm dx\,\mathrm dt)
 \qquad\text{and}\qquad
 \omega_A\notin B_2(\mathrm dx\,\mathrm dt).
\]
The entries of \(A\) can be chosen in \(C^\infty(\R_x\times\R_t)\)
with all derivatives bounded, and \(2\pi\)-periodic in \(t\). For this
matrix there is no finite constant \(K\) such that the parabolic
measure solutions \(u_f\) satisfy
\begin{equation}\label{eq:D2}
 \|N_*u_f\|_{\mathrm L^2(\R_x\times\R_t)}
 \leq K\|f\|_{\mathrm L^2(\R_x\times\R_t)}
 \qquad\text{for every } f\in C_0^\infty(\R_x\times\R_t).
\end{equation}
\end{thm}

We construct \(A\) by joining two symmetric travelling media across a
transition strip. Because the time derivative changes sign in the adjoint
cell problem, the forward and adjoint correctors can yield different mean
fluxes for the same mean gradient. We exploit this by choosing the
travelling profiles so that the two effective matrices have the same
symmetric part and opposite nonzero skew-symmetric parts. Under the
parabolic rescaling \(A_\varepsilon(x,t)=A(x/\varepsilon,t/\varepsilon^2)\),
the transition strip shrinks to the interface \(x=0\). On each side, the
constant skew-symmetric part drops out of the interior equation but still
contributes to the flux. Its jump therefore enters the transmission
condition, which requires the normal component of the limiting flux to
agree across \(x=0\).

To prove that \eqref{eq:D2} fails, suppose that the global parabolic \(\mathrm L^2\) Dirichlet
estimate~\eqref{eq:D2} holds for \(A\). By parabolic scaling, it then
holds for every \(A_\varepsilon\) with the same constant. The convergence
in Proposition~\ref{prop:transmission-limit} allows us to pass this
estimate to the limiting operator. Since its coefficients are independent
of time, Lemma~\ref{lem:autonomous-transfer} yields the corresponding
elliptic \(\mathrm L^2\) Dirichlet estimate by taking boundary data that
agree with a fixed spatial datum on increasingly long time intervals.
After rescaling the normal variable, the limiting elliptic problem
coincides with the transmission problem studied by Kenig, Koch, Pipher
and Toro~\cite{KKPT}, for which this estimate fails.

\begin{rem}
Throughout the paper the parabolic Dirichlet solution is the canonical solution
\eqref{eq:eq2} represented by forward
parabolic measure. The failure of \eqref{eq:D2} means that the
ratios \(\|N_*u_f\|_2/\|f\|_2\) are unbounded as
\(f\) ranges over nonzero smooth compactly supported data. 
The conclusion \(\omega_A\notin B_2\) means that no single constant in
\eqref{eq:Bp} with \(p=2\) works for all surface cubes and their
associated poles. This is consistent with local square integrability
of the Poisson kernel at a fixed pole. In fact, the coefficient \(A\) constructed in the proof of Theorem~\ref{thm:main}
agrees with its boundary trace because it is independent of \(\lambda\).
Moreover, the bound on \(\partial_t A\) makes this trace Lipschitz in
time with values in \(\mathrm L^\infty_x\). Fix a surface cube
\(\Delta_0\) and choose a pole \(P\) admissible for all its subcubes.
By~\cite[Theorem~1.7]{Periodic}, the Poisson kernel at \(P\) satisfies
the reverse H\"older estimate with exponent two on every
\(\Delta_r\subseteq\Delta_0\) with \(r\leq1\). Comparing the normalized
parabolic measures at \(P\) and \(P_0\) on \(\Delta_0\) transfers this
estimate to \(P_0\), giving \eqref{eq:Bp} on the same cubes, see~\cite[Lemmas~2.1 and~2.23 and the proof of Corollary~1.5]{Periodic}. For each fixed \(R>0\), applying the same argument to \(A(Rx,R^2t)\)
and scaling back gives a uniform constant for \(r\leq R\), but this constant may depend on \(R\).
In~\cite{Periodic}, periodicity in all spatial variables gives a
single constant for every radius. Our matrix agrees with different
periodic media for \(x\leq-1\) and \(x\geq1\), joined smoothly across
the strip \(|x|<1\). Although the two media have the same tangential
period, the resulting coefficient is not periodic in \(x\).
\end{rem}

\begin{rem} \label{weightedNT-} The matrix \(A\) in Theorem~\ref{thm:main} is real symmetric and satisfies the temporal
regularity hypothesis of~\cite[Theorem~2.40]{AEN}, that is
\[
 D_t^{1/2}A\in\mathrm L^\infty_x(\mathrm{BMO}_t).
\]
Indeed, since \(A\) and \(\partial_t A\) are bounded, we have
\(|A(x,t)-A(x,t-s)|\lesssim\min\{|s|,1\}\) uniformly in \(x,t\).
Dividing by \(|s|^{3/2}\) and integrating in \(s\) shows that
\(D_t^{1/2}A\) is bounded. By~\cite[Theorem~2.40]{AEN}, for every
\(f\in\mathrm L^2(\mathrm dx\,\mathrm dt)\) there is a unique weak solution
with trace \(f\) in the sense of Whitney averages in the class
\begin{equation}\label{weightedNT}
 \widetilde N_*\!\biggl(\frac{u}{\max\{1,\sqrt{\lambda}\}}\biggr)
 \in\mathrm L^2(\mathrm dx\,\mathrm dt),\quad \widetilde N_*v(x,t):=\sup_{r>0}\biggl(\frac 1 {|{W_r(x,t)}|}\iiint_{W_r(x,t)}|v|^2\, \mathrm d X\, \mathrm d t\biggr)^{1/2},
\end{equation}
where \(W_r(x,t)=(r,2r)\times\Delta_r(x,t)\). The trace condition means that the average of \(|u-f(x,t)|\) over
\(W_r(x,t)\) tends to zero for almost every \((x,t)\) as \(r\downarrow0\).
The denominator in \eqref{weightedNT} equals one for \(0<\lambda\leq1\) and allows growth
at larger heights. The example of Theorem~\ref{thm:main} shows that the same hypothesis
does not imply the global unweighted estimate \eqref{eq:D2} for
parabolic measure solutions. Even a small temporal BMO seminorm does
not suffice if the time period is allowed to vary. Indeed, for \(R>0\), set
\(A_R(x,t)=A(x/R,t/R^2)\) where $A$ is as in Theorem~\ref{thm:main}. Parabolic scaling preserves the failure
of \eqref{eq:D2}, while
\[
 \|D_t^{1/2}A_R\|_{\mathrm L^\infty_x(\mathrm{BMO}_t)}
 =
 R^{-1}\|D_t^{1/2}A\|_{\mathrm L^\infty_x(\mathrm{BMO}_t)}
 \longrightarrow0
 \qquad\text{as }R\to\infty.
\]
\end{rem}

\subsection{Organization of the paper}

Section~\ref{sec:construction} describes how the two travelling
media are joined and derives the cell equations that determine
their effective matrices. In Section~\ref{sec:travelling-cell}
we choose the periodic profiles explicitly and compute the forward
and adjoint cell fluxes. Section~\ref{sec:transmission-limit}
identifies the effective transmission problem and shows that a
global parabolic Dirichlet estimate for \(A\) would pass to the
limit. In Section~\ref{sec:autonomous-transfer} we transfer such
an estimate to the associated elliptic operator, and in
Section~\ref{sec:elliptic-obstruction} we prove that the elliptic
\(\mathrm L^2\) estimate fails. Section~\ref{sec:completion}
completes the proof of Theorem~\ref{thm:main}, rules out an adjoint
solution at bounded distance from the height \(\lambda\), and gives
a counterexample for each prescribed Dirichlet exponent
\(1<q<\infty\). Subsection~\ref{subsec:density-zero} shows that the global
\(\mathrm L^2\) Dirichlet estimate can fail even when the coefficient
agrees with a single periodic medium outside a set of tangential
positions of density zero. Subsection~\ref{subsec:higher-dimensions}
extends the counterexamples to higher spatial dimensions.

\section{Construction of the coefficient matrix}
\label{sec:construction}

We construct a single matrix \(A\) by joining two periodic media
across the strip \(|x|<1\). Let \(a,b,c\) be the smooth
\(2\pi\)-periodic profiles defined in
\eqref{eq:travelling-profiles}--\eqref{eq:travelling-matrix} below, and let
\(\vartheta\) be a smooth odd function with \(|\vartheta|\leq1\) and
\(\vartheta(x)=\operatorname{sgn}x\) for \(|x|\geq1\). In the
coordinate order \(X=(\lambda,x)\), set
\begin{equation}\label{eq:full-travelling-matrix}
 A(x,t)=
 \begin{pmatrix}
  a(x-t)&\vartheta(x)b(x-t)\\
  \vartheta(x)b(x-t)&c(x-t)
 \end{pmatrix}.
\end{equation}
The matrix \(A\) is symmetric, independent of \(\lambda\), and
\(2\pi\)-periodic in time. The profiles are chosen so that \(A\) is
uniformly elliptic. Outside the strip $|x|<1$, the two media differ only in
the sign of their off-diagonal entries. More precisely, for
\(\sigma\in\{-1,1\}\) and \(\sigma x\geq1\), we have
\(A(x,t)=M_\sigma(x-t)\), where
\[
 M_\sigma(z)=
 \begin{pmatrix}
  a(z)&\sigma b(z)\\
  \sigma b(z)&c(z)
 \end{pmatrix}.
\]

To study this matrix at a large spatial scale
\(R=\varepsilon^{-1}\), we rescale a cylinder of spatial radius
\(R\) and time length \(R^2\) to unit size. The matrix in the
rescaled equation is
\begin{equation}\label{eq:parabolic-rescaling}
 A_\varepsilon(x,t)=A(Rx,R^2t)=A(x/\varepsilon,t/\varepsilon^2).
\end{equation}
The transition strip is now \(|x|<\varepsilon\), and it shrinks to
the interface \(x=0\) as \(\varepsilon\downarrow0\). In the variables
\(y=x/\varepsilon\) and \(s=t/\varepsilon^2\), the matrix on
\(\sigma x\geq\varepsilon\) is \(M_\sigma(y-s)\). Each medium is
\(2\pi\)-periodic separately in \(y\) and \(s\), with corresponding
periods \(2\pi\varepsilon\) in \(x\) and \(2\pi\varepsilon^2\) in
\(t\). Joining the two media preserves the time period but breaks
periodicity in \(x\).

Our aim is to identify the equation satisfied by the limit of
solutions \(u_\varepsilon\) as \(\varepsilon\downarrow0\). Write
the rescaled equation in terms of its flux,
\begin{equation}\label{iddenta-}
 \partial_tu_\varepsilon=\operatorname{div}_X J_\varepsilon,
 \qquad
 J_\varepsilon=A_\varepsilon\nabla_Xu_\varepsilon.
\end{equation}
If, along a subsequence, \(u_\varepsilon\to u\) strongly and
\(J_\varepsilon\rightharpoonup J\) weakly in
\(\mathrm L^2_{\mathrm{loc}}\), then passage to the limit in the weak
formulation gives \(\partial_tu=\operatorname{div}_X J\). It remains
to identify \(J\) in terms of \(\nabla_Xu\).  The difficulty in identifying the limiting flux is that
\(\nabla_Xu_\varepsilon\) can oscillate on the same scale as
\(A_\varepsilon\), so the weak limit of their product need not equal
the product of their weak limits.

For each periodic medium \(M_\sigma(y-s)\), its effective matrix is
the constant matrix \(B_\sigma\) relating the macroscopic gradient to
the limiting flux by
\begin{equation}\label{iddenta-+}
 J=B_\sigma\nabla_Xu \qquad\text{on }\{\sigma x>0\}.
\end{equation}
We choose the travelling profiles so that \(B_+\) and \(B_-\) have
the same symmetric part and opposite nonzero skew-symmetric parts.

To recover the individual components of \(J\), observe that for any
smooth \(v=v(X,t)\) the forward equation \eqref{iddenta-} gives
\begin{equation}\label{iddenta}
 \partial_t(u_\varepsilon v)
 -\operatorname{div}_X\!\bigl(
     vJ_\varepsilon
     -u_\varepsilon A_\varepsilon^{\mathsf T}\nabla_Xv
   \bigr)
 =
 u_\varepsilon\!\bigl(
   \partial_t v+
   \operatorname{div}_X(A_\varepsilon^{\mathsf T}\nabla_Xv)
 \bigr).
\end{equation}
The natural choice for recovering \(J_i\) is \(v=X_i\), since
\(\nabla_X X_i=e_i\). With this choice, however, the right-hand
side contains
\(u_\varepsilon\operatorname{div}_X(A_\varepsilon^{\mathsf T}e_i)\),
which need not vanish. This suggests correcting \(X_i\) on each
open side of the interface.  Fix a cylinder \(K\) compactly contained in the open side
\(\{\sigma x>0\}\). For all sufficiently small \(\varepsilon\),
\(K\) lies in \(\{\sigma x>\varepsilon\}\), where
\(A_\varepsilon=M_\sigma(y-s)\). We seek a corrected coordinate
\(w_{\varepsilon,i}^{\sigma,*}\) for this periodic medium that converges
uniformly to \(X_i\) on \(K\) and solves the adjoint equation there.
Taking \(v=w_{\varepsilon,i}^{\sigma,*}\) in \eqref{iddenta} then gives
\begin{equation}\label{iddenta+}
 \partial_t(u_\varepsilon w_{\varepsilon,i}^{\sigma,*})
 -\operatorname{div}_X\!\bigl(
     w_{\varepsilon,i}^{\sigma,*}J_\varepsilon
     -u_\varepsilon A_\varepsilon^{\mathsf T}\nabla_X w_{\varepsilon,i}^{\sigma,*}
   \bigr)
 =0.
\end{equation}
Write \(z_\varepsilon=x/\varepsilon-t/\varepsilon^2\). The corrected
coordinate has the form
\(w_{\varepsilon,i}^{\sigma,*}=X_i+\varepsilon g_i^\sigma(z_\varepsilon)\),
where \(g_i^\sigma\) is periodic. The flux profile and its mean are
\[
 Q_i^{\sigma,*}(z)
 :=M_\sigma(z)^{\mathsf T}\bigl(e_i+e_x(g_i^\sigma)'(z)\bigr),
 \qquad
 q_i^{\sigma,*}:=\frac{1}{2\pi}\int_0^{2\pi}Q_i^{\sigma,*}(z)\,\mathrm dz.
\]
Since the profile depends only on \(y-s\), \(q_i^{\sigma,*}\) is also
its space--time cell average \(\langle Q_i^{\sigma,*}\rangle\).
Periodic averaging on \(K\) gives
\[
 A_\varepsilon^{\mathsf T}\nabla_Xw_{\varepsilon,i}^{\sigma,*}
 =Q_i^{\sigma,*}(z_\varepsilon)
 \rightharpoonup q_i^{\sigma,*}
 \qquad\text{weakly in }\mathrm L^2(K).
\]
Since \(w_{\varepsilon,i}^{\sigma,*}\to X_i\) uniformly on \(K\) and
\(u_\varepsilon\to u\) strongly in \(\mathrm L^2(K)\), we can pass
to the limit in \eqref{iddenta+} to obtain
\[
 \partial_t(X_i u)=\operatorname{div}_X(X_iJ-uq_i^{\sigma,*})
 \qquad\text{in distributions on }\{\sigma x>0\}.
\]
Subtracting \(X_i\partial_tu=X_i\operatorname{div}_XJ\) and using
that \(q_i^{\sigma,*}\) is constant, we obtain
\[
 J_i=q_i^{\sigma,*}\cdot\nabla_Xu.
\]
The mean adjoint fluxes thus determine the rows of the effective
matrix. To construct \(M_\sigma\), we prescribe the forward
correctors and use their cell equations to choose the entries of
\(M_\sigma\). We can then compute its effective matrix one column
at a time from the mean forward fluxes.

Fix \(j\in\{\lambda,x\}\) and
write \(z=y-s\). The affine function \(X\mapsto e_j\cdot X\) has
gradient \(e_j\), but need not solve the parabolic equation in this
medium. We therefore seek a \(2\pi\)-periodic profile \(f_j^\sigma\)
such that the corrected affine function
\begin{equation}\label{eq:forward-corrected-coordinate}
 u_{\varepsilon,j}^\sigma(X,t)
 =e_j\cdot X+\varepsilon f_j^\sigma(z)
 \qquad\text{satisfies}\qquad
 \partial_tu_{\varepsilon,j}^\sigma
 -\operatorname{div}_X\!\bigl(
 M_\sigma(z)\nabla_Xu_{\varepsilon,j}^\sigma\bigr)=0.
\end{equation}
Since \(z=x/\varepsilon-t/\varepsilon^2\) is independent of
\(\lambda\), the correction changes only the tangential component
of the gradient. The full gradient and its flux are therefore
\[
 \nabla_Xu_{\varepsilon,j}^\sigma
 =e_j+e_x(f_j^\sigma)'(z),
 \qquad
 Q_j^\sigma(z)
 =M_\sigma(z)\bigl(e_j+e_x(f_j^\sigma)'(z)\bigr),
\]
where a prime denotes differentiation in \(z\). The periodic
derivative \((f_j^\sigma)'\) has mean zero, so the corrected
gradient has mean \(e_j\). Both the matrix and the corrected gradient repeat from cell
to cell. Their product \(Q_j^\sigma\) therefore has the same
average over any union of complete cells as over a single cell.
For a travelling profile \(h(y-s)\), averaging in \(y\) over one
period gives the same value for every \(s\). Its average over the
space--time cell \([0,2\pi)\times[0,2\pi)\) thus reduces to an
average in \(z\). We define the \(j\)-th column of the effective
matrix \(B_\sigma\) to be the average flux corresponding to \(e_j\),
\begin{equation}\label{eq:effective-flux-columns}
 B_\sigma e_j=\langle Q_j^\sigma\rangle,
 \qquad
 \langle h\rangle=\frac{1}{2\pi}\int_0^{2\pi}h(z)\,\mathrm dz.
\end{equation}
By linearity, \(B_\sigma\xi\) is the average cell flux for any mean
gradient \(\xi\). In Section~\ref{sec:travelling-cell}, pairing the
forward and adjoint cell equations over one period gives
\(q_i^{\sigma,*}=B_\sigma^{\mathsf T}e_i\), as shown in
\eqref{eq:adjoint-averaged-cell}. Proposition~\ref{prop:transmission-limit}
uses this identity to establish \eqref{iddenta-+} for the limiting
solution.

At this point it is useful to distinguish \(B_\sigma\) from the
weak limit of the coefficients themselves. On each open side
\(\sigma x>0\), periodic averaging gives
\(A_\varepsilon\rightharpoonup^*\langle M_\sigma\rangle\) in
\(\mathrm L^\infty_{\mathrm{loc}}\). This limit is symmetric,
since \(M_\sigma(z)\) is symmetric for every \(z\). Expanding
\eqref{eq:effective-flux-columns}, however, gives
\[
 B_\sigma e_j
 =\langle M_\sigma\rangle e_j
  +\bigl\langle(f_j^\sigma)'M_\sigma e_x\bigr\rangle.
\]
Although \((f_j^\sigma)'\) has mean zero, its product with the
varying vector \(M_\sigma e_x\) need not. Any skew part of
\(B_\sigma\) must therefore come from this correction to the
average flux.

To see why time dependence matters, recall that \(z=y-s\).
The time derivative of \(u_{\varepsilon,j}^\sigma\) is
\(-\varepsilon^{-1}(f_j^\sigma)'\), while the spatial divergence
of its flux is \(\varepsilon^{-1}(e_x\cdot Q_j^\sigma)'\).
Cancelling the common factor in
\eqref{eq:forward-corrected-coordinate} gives the cell equation
\begin{equation}\label{celleq}
 -(f_j^\sigma)'-(e_x\cdot Q_j^\sigma)'=0.
\end{equation}
Thus it is the sum \(f_j^\sigma+e_x\cdot Q_j^\sigma\) that is
constant, and not in general the tangential flux \(e_x\cdot Q_j^\sigma\)
itself. 

For comparison, consider the purely spatial profile \(M_\sigma(y)\).
Write \(\phi_j(y)\) for its periodic corrector and
\(q_j=M_\sigma(y)(e_j+e_x\phi_j')\) for its flux. The elliptic cell
equation gives \((e_x\cdot q_j)'=0\). Since the tangential flux is
now constant and \(\langle\phi_i'\rangle=0\), we have
\(\langle\phi_i'(e_x\cdot q_j)\rangle=0\). Hence the elliptic
effective matrix satisfies
\[
 (B_\sigma^{\mathrm{ell}})_{ij}
 =\langle e_i\cdot q_j\rangle
 =\bigl\langle(e_i+e_x\phi_i')\cdot
 M_\sigma(e_j+e_x\phi_j')\bigr\rangle.
\]
The last expression is symmetric in \(i\) and \(j\) because
\(M_\sigma\) is symmetric. For the travelling profile,
\eqref{celleq} allows the tangential flux to vary, so the
cancellation that gives symmetry in the elliptic case need no
longer hold.

For the profiles constructed in Section~\ref{sec:travelling-cell},
the mean forward fluxes give
\begin{equation}\label{eq:intro-matrices}
 B_+=\begin{pmatrix}4&3\\-3&1\end{pmatrix},
 \qquad
 B_-=\begin{pmatrix}4&-3\\3&1\end{pmatrix}.
\end{equation}
For example, in the right-hand medium a mean gradient \(e_\lambda\)
gives mean flux \(-3\) in the \(e_x\)-direction, whereas a mean
gradient \(e_x\) gives mean flux \(3\) in the \(e_\lambda\)-direction.
These are precisely the two quantities that would have to agree for
\(B_+\) to be symmetric.

The effect of the skew parts appears at the interface. Indeed,
writing \(u^\pm\) for the restrictions of the limiting solution
to \(x>0\) and \(x<0\), respectively, we obtain the same equation
on both open sides,
\[
 \partial_tu^\pm
 -4\partial_{\lambda\lambda}u^\pm-\partial_{xx}u^\pm=0.
\]
The off-diagonal entries do not appear because their contributions
to the mixed derivatives cancel. Across \(x=0\), however, the weak
equation requires the flux in the \(e_x\)-direction to have the same
trace from both sides. This flux is the second component of
\(B_\pm\nabla_Xu^\pm\). Reading off the second rows in
\eqref{eq:intro-matrices} therefore gives
\begin{equation}\label{eq:interface-flux}
 \partial_xu^+-3\partial_\lambda u^+
 =
 \partial_xu^-+3\partial_\lambda u^-
 \qquad\text{on }x=0,
\end{equation}
in the sense of conormal traces. To see why continuity of the normal
derivative \(\partial_xu\) would give the wrong condition, take
\(u(\lambda,x,t)=\lambda\). This function solves the equation on
each open side, and both \(u\) and \(\partial_xu\) agree across the
interface. Its flux in the \(e_x\)-direction, however, is \(-3\)
on the right and \(3\) on the left, so it fails
\eqref{eq:interface-flux}. 

The proof uses two passages to the limit. First, for smooth,
compactly supported boundary data, the parabolic measure solutions
for \(A_\varepsilon\) converge locally uniformly to the solution for
the time-independent coefficients \(B(x)=B_{\operatorname{sgn}x}\).
A global \(\mathrm L^2\) Dirichlet estimate for \(A\) would hold
with the same constant for every \(A_\varepsilon\) by parabolic
scaling and would therefore pass to \(B\). Second, by holding the
boundary data fixed in time on increasingly long intervals, we
deduce the corresponding estimate for the elliptic operator with matrix \(B\). After a rescaling of \(\lambda\), this is the
elliptic transmission example studied by Kenig, Koch, Pipher and
Toro~\cite{KKPT}, for which the
\(\mathrm L^2\) estimate fails. In particular, in Section~\ref{sec:elliptic-obstruction}
we show how the transmission condition in \eqref{eq:interface-flux} selects a positive homogeneous profile of
degree \(-\beta\), with \(0<\beta<1/2\), for the elliptic limit.
Comparison with this profile gives a smooth, compactly supported
boundary datum $g$ whose solution satisfies
\(N_{\mathrm{ell}}U_g(x)\gtrsim |x|^{-\beta}\) for large \(|x|\).
This decay is too slow for the global \(\mathrm L^2\) Dirichlet
estimate to hold. Consequently,  the global $\mathrm L^2$ estimate cannot
hold for the original symmetric matrix \(A\).

\section{A symmetric travelling medium and its effective matrices}
\label{sec:travelling-cell}

Fix \(\sigma\in\{-1,1\}\) and suppress the superscript \(\sigma\) on
\(f_j\) and \(Q_j\). We first identify what the two forward
correctors must accomplish. By symmetry of \(M_\sigma\),
\begin{equation}\label{idden}
 (e_\lambda+e_x f_\lambda')\cdot Q_x
 =
 (e_x+e_x f_x')\cdot Q_\lambda.
\end{equation}
For each \(j\), \eqref{celleq} gives \(e_x\cdot Q_j=C_j-f_j\)
for a constant \(C_j\). Expanding \eqref{idden} and collecting the
terms without derivatives of the correctors on the left gives
\begin{equation}\label{iddenuu}
 e_\lambda\cdot Q_x-e_x\cdot Q_\lambda
 =f_x'(e_x\cdot Q_\lambda)-f_\lambda'(e_x\cdot Q_x).
\end{equation}
Since \(B_\sigma e_j=\langle Q_j\rangle\), the averages of the two
terms on the left in \eqref{iddenuu} are \((B_\sigma)_{\lambda x}\) and
\((B_\sigma)_{x\lambda}\), respectively. Averaging and using
\(e_x\cdot Q_j=C_j-f_j\), we therefore obtain
\begin{align}
 (B_\sigma)_{\lambda x}-(B_\sigma)_{x\lambda}
 &=\bigl\langle f_x'(C_\lambda-f_\lambda)
               -f_\lambda'(C_x-f_x)\bigr\rangle\notag\\
 &=C_\lambda\langle f_x'\rangle-C_x\langle f_\lambda'\rangle
   +\langle f_\lambda'f_x\rangle-\langle f_x'f_\lambda\rangle\notag\\
 &=\langle f_\lambda'f_x\rangle-\langle f_x'f_\lambda\rangle
   =2\langle f_\lambda'f_x\rangle.\label{celleq+}
\end{align}
The constants drop out because each periodic derivative has mean
zero. The last equality follows from
\(\langle(f_\lambda f_x)'\rangle=0\), which gives
\(\langle f_x'f_\lambda\rangle=-\langle f_\lambda'f_x\rangle\).
To obtain opposite nonzero skew parts, we choose the correctors $f_\lambda$ and $f_x$ so
that \(\langle f_\lambda'f_x\rangle\) is nonzero and changes sign
with \(\sigma\).

We first prescribe the tangential corrector \(f_x\). We let \(f_x(z)=\chi(z)\) and use the cell equation to determine
the coefficient \(c\). The corrected coordinate
\(u_{\varepsilon,x}^\sigma=x+\varepsilon\chi(z)\) is independent of
\(\lambda\). Since \(\partial_xz=1/\varepsilon\), its gradient is
\((1+\chi'(z))e_x\). Its flux is therefore \(1+\chi'(z)\) times the
second column of \(M_\sigma\), with tangential component
\begin{equation}\label{eq:tangential-corrector-flux}
 e_x\cdot Q_x(z)=c(z)(1+\chi'(z)).
\end{equation}
By \eqref{celleq}, the sum of this flux and \(\chi\) must be a
constant \(C_x\), that is 
\begin{equation}\label{eq:tangential-corrector-fluxbla}
\chi(z)+c(z)(1+\chi'(z))=C_x.
\end{equation}
We now choose \(\chi\) to have mean zero and take
\(C_x=1\), so that the mean tangential flux is one. Equation
\eqref{eq:tangential-corrector-fluxbla} then reads
\(c(1+\chi')=1-\chi\), which leads us to set
\begin{equation}\label{eq:travelling-profiles}
 m={\sqrt{15}}/4,\qquad \chi(z)=m\sin z,\qquad
 \rho(z)=1+\chi'(z),\qquad c(z)={(1-\chi(z))}/{\rho(z)}.
\end{equation}
Since \(m<1\), both \(1-\chi\) and \(\rho=1+m\cos z\) are strictly
positive. Thus \(c\) is smooth, positive, and periodic. The specific
value of \(m\) is chosen so that \(\langle c\rangle=4\), as computed in
\eqref{eq:travelling-averages} below.

We next prescribe the normal corrector in the form \(f_\lambda=-\sigma F\).
Taking \(C_\lambda=0\) in \eqref{celleq} gives
\(e_x\cdot Q_\lambda=-f_\lambda=\sigma F\), so that
\((B_\sigma)_{x\lambda}=\sigma\langle F\rangle\).
Together with \eqref{celleq+} and periodic integration by parts, this gives
\[
 \begin{aligned}
 \frac{(B_\sigma)_{\lambda x}-(B_\sigma)_{x\lambda}}{2}
 &= -\sigma\langle F'\chi\rangle
  = \sigma\langle F\chi'\rangle,\qquad
 \frac{(B_\sigma)_{\lambda x}+(B_\sigma)_{x\lambda}}{2}
 = \sigma\langle F(1+\chi')\rangle.
 \end{aligned}
\]
We want the skew part to be nonzero and to change sign with \(\sigma\),
while the symmetric off-diagonal entry vanishes. The choice \(F=c\chi'\)
achieves both, since \(c(1+\chi')=1-\chi\) and hence
\[
 \langle F\chi'\rangle=\langle c(\chi')^2\rangle>0,
 \qquad
 \langle F(1+\chi')\rangle=\langle(1-\chi)\chi'\rangle=0.
\]
 It remains to choose the entries of \(M_\sigma\) so that
\(f_\lambda=-\sigma F\) satisfies the normal cell equation.
The tangential component of its flux is
\(e_x\cdot Q_\lambda=\sigma b+cf_\lambda'=\sigma(b-cF')\). Equating this to
\(\sigma F\) gives \(b=F+cF'\). We choose the remaining entry
\(a\) so that \(\det M_\sigma=ac-b^2=c>0\).  Altogether, we set
\begin{equation}\label{eq:travelling-matrix}
 F=c(\rho-1)=c\chi',\qquad b=F+cF',\qquad a=1+{b^2}/{c}.
\end{equation}
With these choices the normal cell equation holds, since
\begin{equation}\label{eq:normal-corrector-flux}
 e_x\cdot Q_\lambda=\sigma(b-cF')=\sigma F=-f_\lambda.
\end{equation}
Subtracting the mean of either corrector changes its integration
constant but leaves its flux unchanged. Since \(c>0\) and \(\det M_\sigma=ac-b^2=c\), both matrices
\(M_\sigma\) are positive definite. Smoothness and periodicity give
uniform ellipticity and boundedness with the same constants for both
signs. The matrix \(A\) in \eqref{eq:full-travelling-matrix} is their
pointwise convex combination with weights
\((1+\vartheta(x))/2\) and \((1-\vartheta(x))/2\), so it has the
same ellipticity bounds. All its derivatives are bounded.

It remains to evaluate the four entries of \(B_\sigma\) using
\eqref{eq:effective-flux-columns}. From
\eqref{eq:travelling-profiles},
\begin{equation}\label{eq:travelling-averages}
 \langle c\rangle=4,\qquad
 \langle c\rho\rangle=1,\qquad
 \langle c\rho^2\rangle=1.
\end{equation}
Indeed, \(\sin z/(1+m\cos z)\) has mean zero and
\(\langle(1+m\cos z)^{-1}\rangle=(1-m^2)^{-1/2}=4\).
The other two identities follow by averaging \(1-\chi\) and
\((1-\chi)(1+\chi')\), respectively. It also follows that
\[
 \langle F\rangle=\langle c\rho-c\rangle=-3,
 \qquad
 \langle {F^2}/{c}\rangle
 =\langle c(\rho-1)^2\rangle=3.
\]
Averaging the tangential fluxes in \eqref{eq:tangential-corrector-flux}
and \eqref{eq:normal-corrector-flux} gives
\((B_\sigma)_{xx}=\langle c\rho\rangle=1\) and
\((B_\sigma)_{x\lambda}=\sigma\langle F\rangle=-3\sigma\).
For the other off-diagonal entry, \eqref{celleq+} gives
\[
 (B_\sigma)_{\lambda x}-(B_\sigma)_{x\lambda}
 =-2\sigma\langle F'\chi\rangle
 =2\sigma\langle F\chi'\rangle
 =2\sigma\langle F^2/c\rangle=6\sigma .
\]
Finally, the normal flux in the normal direction has mean
\[
 \langle a-bF'\rangle
 =1+\langle bF/c\rangle
 =1+\langle F^2/c+FF'\rangle=4.
\]
Hence
\begin{equation}\label{eq:travelling-effective}
 B_\sigma=\begin{pmatrix}4&3\sigma\\-3\sigma&1\end{pmatrix}.
\end{equation}
Formula \eqref{eq:travelling-effective} also shows that the profiles
\(M_+\) and \(M_-\) are distinct as identical profiles would give the
same cell problems and hence the same effective matrix. To see why
joining them destroys tangential periodicity, suppose that \(A\) had
a tangential period \(p>0\). On \(x\geq1\),
periodicity would give \(M_+(x+p-t)=M_+(x-t)\) for every \(t\).
As \(x-t\) ranges over \(\mathbb R\), \(p\) would also be a period
of \(M_+\). Now fix \(x\leq-1\) and choose an integer \(k\) such
that \(x+kp\geq1\). Then, for every \(t\),
\[
 M_-(x-t)=A(x,t)=A(x+kp,t)=M_+(x+kp-t)=M_+(x-t).
\]
This would force \(M_-=M_+\). Thus \(A\) has no tangential period,
although each of the two media has period \(2\pi\) in \(x\). Since \(A\) is independent of
\(\lambda\), it is precisely the joining of the two media that
breaks the full spatial periodicity used in~\cite{Periodic} to
extend the small-scale \(B_2\) estimate to all scales.

\subsection{The mean adjoint
flux}

For the compactness argument we also need to identify the mean adjoint
flux. Since \(M_\sigma\) is symmetric, the forward and adjoint cell
problems have the same coefficient matrix, but the time derivatives
have opposite signs. For \(i\in\{\lambda,x\}\), we seek a periodic
adjoint corrector \(g_i(z)\) with flux
\[
 Q_i^*(z)=M_\sigma(z)\bigl(e_i+e_x g_i'(z)\bigr).
\]
Since \(z=y-s\), the adjoint time derivative contributes
\(-\partial_s g_i(z)=g_i'(z)\).  The adjoint cell equation is therefore
\begin{equation}\label{eq:adjoint-cell-equation}
 g_i'-(e_x\cdot Q_i^*)'=0.
\end{equation}
Thus \(e_x\cdot Q_i^*-g_i\) is constant in \(z\) and we denote this
constant by \(K_i\). Taking the tangential component of
\(Q_i^*=M_\sigma(e_i+e_xg_i')\) gives
\[
 e_x\cdot Q_i^*=(M_\sigma)_{xi}+cg_i',
\]
so the corrector must satisfy the first-order equation
\[
 cg_i'-g_i=K_i-(M_\sigma)_{xi}.
\]
We first construct a periodic solution to this equation with \(K_i=0\) and then
normalize its mean. Set
\[
 I_c(z)=\int_0^z\frac{\mathrm dr}{c(r)}.
\]
Dividing the equation by \(c\) and multiplying by the integrating
factor \(e^{-I_c}\) gives
\[
 \bigl(e^{-I_c(z)}g_i(z)\bigr)'
 =-e^{-I_c(z)}\frac{(M_\sigma(z))_{xi}}{c(z)}.
\]
Integrating over one period yields
\[
 g_i(2\pi)
 =e^{I_c(2\pi)}
 \left(
  g_i(0)-\int_0^{2\pi}
  e^{-I_c(r)}\frac{(M_\sigma(r))_{xi}}{c(r)}\,\mathrm dr
 \right).
\]
Since \(c>0\), we have \(e^{I_c(2\pi)}>1\). Hence there is exactly
one choice of \(g_i(0)\) for which \(g_i(2\pi)=g_i(0)\). For this
choice, \(g_i(z+2\pi)\) and \(g_i(z)\) solve the same equation with
the same initial value, so \(g_i\) is periodic. It is smooth because
the coefficients are smooth. Finally, replacing \(g_i\) by \(g_i-\langle g_i\rangle\) leaves
\(g_i'\), and hence the flux \(Q_i^*\), unchanged. The normalized
corrector still satisfies \(e_x\cdot Q_i^*=g_i+K_i\), with only the
value of \(K_i\) adjusted.

To compute the mean adjoint flux, recall that
\(e_x\cdot Q_j=C_j-f_j\) for the forward corrector, whereas
\(e_x\cdot Q_i^*=K_i+g_i\) for the adjoint corrector. Since periodic
derivatives have mean zero, integration by parts gives
\begin{equation}\label{eq:cell-flux-cancellation}
 \langle(e_x\cdot Q_j)g_i'\rangle
 =-\langle f_jg_i'\rangle
 =\langle f_j'g_i\rangle
 =\langle(e_x\cdot Q_i^*)f_j'\rangle.
\end{equation}
By symmetry of \(M_\sigma\),
\[
 (e_i+e_xg_i')\cdot Q_j
 =
 (e_j+e_xf_j')\cdot Q_i^*.
\]
Upon averaging, the terms involving \(g_i'\) and \(f_j'\) cancel
by \eqref{eq:cell-flux-cancellation}. Since
\(\langle Q_j\rangle=B_\sigma e_j\), we obtain
\[
 e_j\cdot\langle Q_i^*\rangle
 =e_i\cdot B_\sigma e_j
 =(B_\sigma)_{ij}
 =e_j\cdot B_\sigma^{\mathsf T}e_i,
 \qquad j\in\{\lambda,x\}.
\]
Thus, for fixed \(i\), the vectors \(\langle Q_i^*\rangle\) and
\(B_\sigma^{\mathsf T}e_i\) have the same \(\lambda\)- and
\(x\)-components. Hence
\begin{equation}\label{eq:adjoint-averaged-cell}
 \langle Q_i^*\rangle=B_\sigma^{\mathsf T}e_i .
\end{equation}

\section{Passage to the effective transmission problem}
\label{sec:transmission-limit}

Let \(A_\varepsilon\) be as in \eqref{eq:parabolic-rescaling} and set
\(B(x)=B_{\operatorname{sgn}x}\), where \(B_\pm\) are given by
\eqref{eq:travelling-effective}. The rescaled cutoff
\(\vartheta(x/\varepsilon)\) joins the two periodic media across the
strip \(|x|<\varepsilon\), which shrinks to \(x=0\) as
\(\varepsilon\downarrow0\).  For two space--time periodic media meeting at a flat interface,
Zhang~\cite[Theorem~1.1]{Zhang} showed that the effective coefficient
on each side is the homogenized matrix of the corresponding medium.
In our setting, the explicit travelling correctors identify the weak
limit of the flux as \(B_\sigma\nabla_X u\) on \(\{\sigma x>0\}\).
The weak formulation on the whole half-plane then gives continuity
of the conormal flux across \(x=0\) in the weak sense. If the global
\(\mathrm L^2\) Dirichlet estimate holds for \(A\), parabolic scaling
gives the same estimate for \(A_\varepsilon\), uniformly in
\(\varepsilon\). Local uniform convergence of the solutions and
Fatou's lemma then give the estimate for the limiting operator.

\begin{prop}\label{prop:transmission-limit}
Let \(f\in C_0^\infty(\mathbb R_x\times\mathbb R_t)\), and let
\(u_\varepsilon\) and \(u\) be the parabolic measure solutions with
datum \(f\) for \(\mathcal H_{A_\varepsilon}\) and \(\mathcal H_B\),
respectively. Then \(u_\varepsilon\to u\) locally uniformly in
\(H\times\mathbb R\), and
\[
 A_\varepsilon\nabla_Xu_\varepsilon
 \rightharpoonup B(x)\nabla_Xu
 \qquad\text{weakly in }\mathrm L^2_{\rm loc}(H\times\mathbb R).
\]
If the global \(\mathrm L^2\)
Dirichlet estimate \eqref{eq:D2} holds for \(\mathcal H_A\) with constant \(K\), then
\begin{equation}\label{eq:effective-dirichlet-estimate}
 \|N_*u\|_{\mathrm L^2(\mathbb R^2)}
 \leq K\|f\|_{\mathrm L^2(\mathbb R^2)}.
\end{equation}
\end{prop}

\begin{proof} In the following we first identify the parabolic measure solutions \(u_\varepsilon\) and $u$
on each finite time strip with the variational solutions having
lateral datum \(f\) and zero initial value at a time preceding
the support of \(f\). This gives the uniform energy bound needed
for the compactness argument.

Choose \(t_-\) strictly before the time support of \(f\), fix
\(S>t_-\), and put \(I=(t_-,S)\). Let \(F\) be a smooth lifting of
\(f\), compactly supported in \(\overline H\times\mathbb R\) and
vanishing for \(t\leq t_-\). By the standard variational theory on
\(\mathrm H^1_0(H)\hookrightarrow\mathrm L^2(H)\hookrightarrow\mathrm H^{-1}(H)\),
there is a unique zero-trace energy solution \(w_\varepsilon\) of
\[
 \mathcal H_{A_\varepsilon}w_\varepsilon
 =\operatorname{div}(A_\varepsilon\nabla F)-\partial_t F
 \quad\text{in }H\times I,\qquad w_\varepsilon(\cdot,t_-)=0.
\]
Then \(v_\varepsilon=F+w_\varepsilon\) solves the homogeneous equation
on \(H\times I\) with lateral data \(f\) and zero initial value.
Testing the equation for \(w_\varepsilon\) with \(w_\varepsilon\) gives, by ellipticity
and Young's inequality,
\begin{equation}\label{eq:uniform-strip-energy}
 \|v_\varepsilon\|_{\mathrm L^\infty(I;\mathrm L^2(H))}
 +\|\nabla v_\varepsilon\|_{\mathrm L^2(H\times I)}
 +\|\partial_tv_\varepsilon\|_{\mathrm L^2(I;\mathrm H^{-1}(H))}
 \leq C_{F,I},
\end{equation}
with \(C_{F,I}\) independent of \(\varepsilon\). Here
\(\mathrm H^{-1}(H)=(\mathrm H^1_0(H))'\), and the last bound follows
from \(\partial_tv_\varepsilon=\operatorname{div}(A_\varepsilon\nabla
v_\varepsilon)\). The maximum principle gives
\(|v_\varepsilon|\leq\|f\|_\infty\).

We now identify \(v_\varepsilon\) with the parabolic measure solution
\(u_\varepsilon\), which attains \(f\) continuously by
\cite[Section~1.3]{AENDirichlet}. To see that \(v_\varepsilon\) also
attains \(f\) continuously, fix a flat boundary point \(P\) with time
coordinate in \(I\) and let \(\delta>0\). Choose a smooth boundary
cutoff \(0\leq\eta\leq1\), equal to one near \(P\) and supported
where \(|f-f(P)|<\delta\) at times in \(I\). Let \(z\) be the
variational solution on the strip with lateral datum \(\eta(f-f(P))\)
and zero initial value. The maximum principle gives
\(\|z\|_\infty\leq\delta\). Near \(P\), the solution
\(v_\varepsilon-f(P)-z\) has zero Sobolev trace on the flat boundary.
Its odd reflection across \(\lambda=0\) is a weak solution in a full
cylinder when the coefficient on the reflected side is conjugated by
\(\operatorname{diag}(-1,1)\). By interior H\"older continuity and
oddness, the reflected solution vanishes at \(P\). Thus
\(\limsup_{Z\to P}|v_\varepsilon(Z)-f(P)|\leq\delta\), and letting
\(\delta\downarrow0\) gives the desired continuity.

Both solutions vanish on an interval immediately after \(t_-\), by
energy uniqueness for \(v_\varepsilon\) and causality for
\(u_\varepsilon\), see~\cite[Lemma~2.6]{Periodic}. Their difference
\(w=v_\varepsilon-u_\varepsilon\) thus extends by zero
to a bounded weak solution on \(H\times(-\infty,S)\) which vanishes
continuously on the flat boundary.

To apply the boundary H\"older estimate, we verify that \(w\) also
has zero Sobolev trace there. Choose a smooth cutoff \(\zeta\)
supported in a compact portion of \(\overline H\times(-\infty,S)\).
For \(\delta>0\), the truncations \(w_\delta^\pm=(\pm w-\delta)_+\)
vanish in a neighbourhood of the flat boundary on the support of
\(\zeta\), by continuity. The interior Caccioppoli inequality for
these truncations gives
\[
 \iiint |\nabla_X(\zeta w_\delta^\pm)|^2\, \mathrm d X\, \mathrm d t
 \leq C\iiint (w_\delta^\pm)^2
      \bigl(|\nabla_X\zeta|^2+|\zeta\,\partial_t\zeta|\bigr)\, \mathrm d X\, \mathrm d t.
\]
The right-hand side is bounded independently of \(\delta\).
As \(\delta\downarrow0\), \(\zeta w_\delta^\pm\) converge in
\(\mathrm L^2\) to \(\zeta(\pm w)_+\). By weak compactness and the strong \(\mathrm L^2\) convergence,
both limits \(\zeta(\pm w)_+\) belong to
\(\mathrm L^2((-\infty,S);\mathrm H^1_0(H))\).
Their difference \(\zeta w\) therefore belongs to the same space.
Since \(\zeta\) is arbitrary, \(w\) has locally square-integrable
spatial gradient up to the flat boundary and zero Sobolev trace
on \(\lambda=0\) for almost every \(t<S\).

At a fixed interior point \((\lambda,x,t)\), the flat-boundary
H\"older estimate of~\cite[Lemma~2.2]{Periodic} on backward
cylinders of radius \(R>2\lambda\) now gives
\[
 |w(\lambda,x,t)|\leq C(\lambda/R)^\gamma\|f\|_\infty .
\]
Letting \(R\to\infty\) yields \(v_\varepsilon=u_\varepsilon\).
Thus \eqref{eq:uniform-strip-energy} holds for \(u_\varepsilon\).
The same construction and identification apply to the coefficient \(B\).

Write \(J_\varepsilon=A_\varepsilon\nabla u_\varepsilon\). The
bounds in \eqref{eq:uniform-strip-energy} give weak compactness of
the gradients and fluxes in \(\mathrm L^2(H\times I)\). On bounded
spatial subdomains, the time derivative bound gives local strong
compactness of the solutions by the Aubin--Lions lemma. Thus, after
a diagonal extraction,
\begin{equation}\label{eq:compactness-limits}
 u_\varepsilon\to u_0\quad\text{strongly in }\mathrm L^2_{\rm loc},
 \qquad
 \nabla u_\varepsilon\rightharpoonup\nabla u_0,\quad
 J_\varepsilon\rightharpoonup J
 \quad\text{weakly in }\mathrm L^2(H\times I).
\end{equation}
The lateral and initial data also pass to the limit. Indeed,
\(u_\varepsilon-F\) converges weakly, along the same subsequence, in
the energy space
\(\mathrm L^2(I;\mathrm H^1_0(H))\cap
  \mathrm H^1(I;\mathrm H^{-1}(H))\).
Its limit \(u_0-F\) has zero lateral trace. Evaluation at \(t_-\)
is continuous from this space into \(\mathrm L^2(H)\), so
\(u_0(\cdot,t_-)=0\) as well. Passing to the limit in
\(\partial_tu_\varepsilon=\operatorname{div}J_\varepsilon\) gives
\begin{equation}\label{eq:whole-flux-identity}
 \partial_tu_0=\operatorname{div}J
 \quad\text{in }H\times I,
\end{equation}
including across \(x=0\). By the uniform bound and interior
H\"older estimates, the same subsequence, after further extraction,
converges locally uniformly to the continuous representative of
\(u_0\).

Fix a sign \(\sigma\) and a bounded open cylinder
\(K\Subset(H\cap\{\sigma x>0\})\times I\). For sufficiently small
\(\varepsilon\), \(K\) lies outside the transition strip. On \(K\)
write \(z=x/\varepsilon-t/\varepsilon^2\), and let \(g_i\) be the
adjoint periodic profile on this side for \(i\in\{\lambda,x\}\).
Writing \(X_i=e_i\cdot X\), the corrected coordinate and its flux are
\begin{equation}\label{eq:adjoint-corrected-coordinate}
 w_{\varepsilon,i}^*(X,t)
 =e_i\cdot X+\varepsilon g_i(z),
 \qquad
 Q_{\varepsilon,i}^*
 =A_\varepsilon^{\mathsf T}\nabla w_{\varepsilon,i}^*,
\end{equation}
where the transpose indicates the adjoint equation, although
\(A_\varepsilon^{\mathsf T}=A_\varepsilon\). By
\eqref{eq:adjoint-cell-equation},
\(-\partial_tw_{\varepsilon,i}^*=\operatorname{div}Q_{\varepsilon,i}^*\).
Since \(g_i\) is bounded, \eqref{eq:adjoint-corrected-coordinate}
gives \(w_{\varepsilon,i}^*\to X_i\) uniformly on \(K\).

We next show that each component of \(Q_{\varepsilon,i}^*(X,t)=Q_i^*(z)\)
converges weakly to its mean. Let \(h\) be a component of \(Q_i^*\)
and set
\[
 P_h(z)=\int_0^z\bigl(h(r)-\langle h\rangle\bigr)\,\mathrm dr.
\]
Since the integrand has mean zero, \(P_h\) is periodic and bounded.
Moreover, \(\partial_xz=1/\varepsilon\), so
\(h(z)-\langle h\rangle=\varepsilon\,\partial_x P_h(z)\).
For \(\varphi\in C_0^\infty(K)\), integration by parts in \(x\) gives
\[
 \left|\iiint_K\bigl(h(z)-\langle h\rangle\bigr)\varphi
              \,\mathrm dX\,\mathrm dt\right|
 \leq \varepsilon\|P_h\|_\infty
        \|\partial_x\varphi\|_{\mathrm L^1(K)}
 \longrightarrow0.
\]
The uniform \(\mathrm L^2(K)\) bound on \(h(z)\) extends this
convergence by density to every \(\mathrm L^2(K)\) test function.
Applying the argument to both flux components and using
\eqref{eq:adjoint-averaged-cell}, we conclude that
\[
 Q_{\varepsilon,i}^*\rightharpoonup
 \langle Q_i^*\rangle=B_\sigma^{\mathsf T}e_i
 \qquad\text{weakly in }\mathrm L^2(K).
\]

On this same cylinder the forward and adjoint equations read
\[
 \partial_tu_\varepsilon=\operatorname{div}J_\varepsilon,
 \qquad
 \partial_tw_{\varepsilon,i}^*
 =-\operatorname{div}Q_{\varepsilon,i}^*,
\]
and \(w_{\varepsilon,i}^*\) is smooth there.  To identify the \(i\)-th component of the weak flux limit, we pair
the forward solution \(u_\varepsilon\) with the adjoint corrected
coordinate \(w_{\varepsilon,i}^*\). The terms involving both
gradients cancel, since
\[
 \nabla_X w_{\varepsilon,i}^*\cdot J_\varepsilon
 =\nabla_X w_{\varepsilon,i}^*\cdot A_\varepsilon\nabla_Xu_\varepsilon
 =\nabla_Xu_\varepsilon\cdot
     A_\varepsilon^{\mathsf T}\nabla_X w_{\varepsilon,i}^*
 =\nabla_Xu_\varepsilon\cdot Q_{\varepsilon,i}^*.
\]
The distributional product rule therefore gives
\begin{equation}\label{eq:forward-adjoint-product}
 \partial_t(u_\varepsilon w_{\varepsilon,i}^*)
 =\operatorname{div}\!\left(
     w_{\varepsilon,i}^*J_\varepsilon
     -u_\varepsilon Q_{\varepsilon,i}^*\right).
\end{equation}
We may now pass to the limit in \eqref{eq:forward-adjoint-product}
without taking a limit of the product of two weakly convergent gradients. Since
\(w_{\varepsilon,i}^*\to X_i\) uniformly on the cylinder and
\(J_\varepsilon\rightharpoonup J\) in \(\mathrm L^2\), the first
flux term converges weakly in \(\mathrm L^2\) to \(X_iJ\).
For the second, \eqref{eq:compactness-limits} gives strong
\(\mathrm L^2\) convergence of \(u_\varepsilon\) to \(u_0\) on this cylinder, while
\(Q_{\varepsilon,i}^*\rightharpoonup B_\sigma^{\mathsf T}e_i\)
weakly in \(\mathrm L^2\). Their product therefore converges in
distributions to \(u_0B_\sigma^{\mathsf T}e_i\). As
\(u_\varepsilon w_{\varepsilon,i}^*\to u_0X_i\) strongly in
\(\mathrm L^2\) as well, we obtain
\begin{equation}\label{eq:limit-product-identity}
 \partial_t(X_i u_0)
 =\operatorname{div}\!\left(X_iJ-u_0B_\sigma^{\mathsf T}e_i\right).
\end{equation}
To identify \(J_i\), note that \(X_i\) is independent of \(t\) and
\(\nabla_X X_i=e_i\). Hence, in the sense of distributions,
\[
 \partial_t(X_i u_0)=X_i\partial_tu_0,
 \qquad
 \operatorname{div}_X(X_iJ)
 =X_i\operatorname{div}_XJ+J_i.
\]
Moreover, \(B_\sigma\) is constant on the side under consideration,
so
\[
 \operatorname{div}_X(u_0B_\sigma^{\mathsf T}e_i)
 =(B_\sigma^{\mathsf T}e_i)\cdot\nabla_Xu_0
 =(B_\sigma\nabla_Xu_0)_i.
\]
Thus \eqref{eq:limit-product-identity} reads
\[
 X_i\partial_tu_0
 =X_i\operatorname{div}_XJ+J_i-(B_\sigma\nabla_Xu_0)_i.
\]
By \eqref{eq:whole-flux-identity},
\(\partial_tu_0=\operatorname{div}_XJ\), so the terms multiplied
by \(X_i\) cancel. This gives $$J_i=(B_\sigma\nabla_Xu_0)_i$$ for both
\(i=\lambda\) and \(i=x\). Since the argument applies to either
choice of \(\sigma\), we have \(J=B_+\nabla_Xu_0\) almost everywhere
in \(x>0\) and \(J=B_-\nabla_Xu_0\) almost everywhere in \(x<0\).
The interface \(\{x=0\}\) has Lebesgue measure zero, so these two
identities determine the \(\mathrm L^2\) field \(J\) almost everywhere
on \(H\times I\). Thus $$\mbox{\(J=B(x)\nabla_Xu_0\) almost everywhere,
where \(B(x)=B_{\operatorname{sgn}x}\)}.$$

The correctors identify the limiting flux \(J^\pm=B_\pm\nabla_Xu_0^\pm\)
on each open side of \(\Sigma=\{x=0\}\), while testing the global weak
equation~\eqref{eq:whole-flux-identity} across \(\Sigma\) yields the
transmission condition. The point is that
\eqref{eq:whole-flux-identity} holds on the whole of \(H\times I\).
Substituting \(J=B(x)\nabla_Xu_0\) gives
\[
 \iiint_{H\times I}
 \bigl[-u_0\,\partial_t\varphi
       +B(x)\nabla_Xu_0\cdot\nabla_X\varphi\bigr]
 \,\mathrm dX\,\mathrm dt=0
 \qquad\text{for every }\varphi\in C_0^\infty(H\times I).
\]
To see the interface condition explicitly, let
\(\Sigma=\{x=0\}\cap(H\times I)\) and
\(J^\pm=B_\pm\nabla_Xu_0^\pm\). The two restrictions of \(u_0\)
already have the same trace on \(\Sigma\), since
\(u_0\in\mathrm L^2(I;\mathrm H^1(H))\). To compare the flux traces,
split the integral into the regions \(x<0\) and \(x>0\). On each side the space--time field
\((J^\pm,-u_0^\pm)\) is locally square integrable up to \(\Sigma\)
and has zero divergence. Integration by parts therefore defines its
weak normal trace on \(\Sigma\). The outward normals point in the
\(e_x\)-direction on the left and the \(-e_x\)-direction on the
right, so the two interface terms give
\begin{equation}\label{trans}
 0=\bigl\langle J^-\cdot e_x-J^+\cdot e_x,\,
                \varphi|_\Sigma\bigr\rangle.
\end{equation}
Since \(\varphi|_\Sigma\) is arbitrary, the normal fluxes, measured
in the same direction, agree in the sense of conormal traces.
Substituting the second rows of \eqref{eq:intro-matrices} into
\eqref{trans} gives \eqref{eq:interface-flux}.

The limit \(u_0\) has the same lateral trace \(f\) and zero initial
value at \(t_-\) as \(u\). Their difference therefore solves the
homogeneous equation with zero initial and lateral data. Testing with
the difference and using ellipticity gives \(u_0=u\) by energy
uniqueness. Every sequence \(\varepsilon_k\downarrow0\) thus has a
subsequence converging locally uniformly to \(u\) on \(H\times I\).
Since \(t_-\) can be chosen arbitrarily far in the past and \(S\)
arbitrarily far in the future, this gives local uniform convergence
of the whole family on \(H\times\mathbb R\). The fluxes likewise
converge weakly in \(\mathrm L^2_{\rm loc}\) along the whole family,
since every subsequential weak limit equals \(B(x)\nabla_Xu\).

To transfer the boundary estimate, set
\(v(X,t)=u_\varepsilon(\varepsilon X,\varepsilon^2t)\)
and \(g(x,t)=f(\varepsilon x,\varepsilon^2t)\). Then \(v\) is the
parabolic measure solution for the original coefficient \(A\) with
boundary data \(g\). Parabolic dilation preserves the cone aperture,
and a change of boundary variables gives
\begin{equation}\label{eq:boundary-norm-scaling}
 \|N_*v\|_2=\varepsilon^{-3/2}\|N_*u_\varepsilon\|_2,
 \qquad \|g\|_2=\varepsilon^{-3/2}\|f\|_2.
\end{equation}
Applying the assumed estimate to \(v\) and cancelling the common
factor gives
\begin{equation}\label{eq:effective-dirichlet-estimateagain}
 \|N_*u_\varepsilon\|_{\mathrm L^2(\mathbb R^2)}
 \leq K\|f\|_{\mathrm L^2(\mathbb R^2)}
\end{equation}
with the same constant \(K\) for every \(\varepsilon>0\). At each boundary point,
interior pointwise convergence gives
\(
 N_*u\leq\liminf_{\varepsilon\downarrow0}N_*u_\varepsilon
\)
by taking the supremum over its cone. Fatou's lemma gives the desired
bound.
\end{proof}

\begin{rem}
The correctors identify the flux on the two open sides of \(x=0\).
The conservation law \eqref{eq:whole-flux-identity}, tested across
the interface, supplies the conormal matching condition
\eqref{eq:interface-flux} without a corrector in the transition strip.
This condition determines the decay exponent of the barrier in
Section~\ref{sec:elliptic-obstruction}. The passage of the Dirichlet
estimate uses only convergence of the solutions in the interior.
\end{rem}

\section{Passage from parabolic to elliptic Dirichlet estimates}
\label{sec:autonomous-transfer}

Recall that \(H=\{(\lambda,x)\in\R^2:\lambda>0\}\), and let \(C=C(X)\) be a
real, bounded, uniformly elliptic matrix on \(H\), independent of time.
Set
\[
 L_C=-\operatorname{div}_X(C\nabla_X),
 \qquad
 \mathcal H_C=\partial_t+L_C.
\]
For a function \(U\) on \(H\), define its elliptic nontangential
maximal function by
\[
 N_{\mathrm{ell}}U(x)
 :=
 \sup_{\substack{(\lambda,y)\in H,\, |y-x|<h\lambda}}
 |U(\lambda,y)|,
 \qquad x\in\R,
\]
where \(h>0\) is the aperture in \eqref{eq:parabolic-cone}.

In their study of real symmetric, time-independent coefficients,
Litsg{\aa}rd and the author~\cite[Theorem~3.2]{LitsgardNystrom}
transfer reverse H\"older estimates from elliptic to parabolic measure.
Here we pass from a parabolic
\(\mathrm L^2\) Dirichlet estimate for \(\mathcal H_C\) to the
elliptic estimate for \(L_C\). The argument applies to nonsymmetric
coefficients as well. The idea is to
prescribe the same spatial boundary datum \(g\) throughout a long
time interval. Since the elliptic extension of \(g\) is a stationary
solution of \(\mathcal H_C u=0\), we can compare it with the parabolic
solution in the middle of the interval and then let the length of
the interval tend to infinity.

\begin{lem}\label{lem:autonomous-transfer}
Assume that for every \(f\in C_0^\infty(\mathbb R\times\mathbb R)\)
the parabolic measure solution \(u_f\) for \(\mathcal H_C\) satisfies
\begin{equation}\label{eq:autonomous-parabolic-estimate}
 \|N_*u_f\|_{\mathrm L^2(\mathbb R\times\mathbb R)}
 \leq K\|f\|_{\mathrm L^2(\mathbb R\times\mathbb R)}.
\end{equation}
Then, for every \(g\in C_0^\infty(\mathbb R)\), the elliptic measure
solution \(U_g\) for \(L_C\) with boundary values \(g\) satisfies
\begin{equation}\label{eq:transferred-elliptic-estimate}
 \|N_{\mathrm{ell}} U_g\|_{\mathrm L^2(\mathbb R)}
 \leq 2K\|g\|_{\mathrm L^2(\mathbb R)}.
\end{equation}
Symmetry of \(C\) is not required.
\end{lem}

\begin{proof}
Fix \(\eta\in C_0^\infty((-2,2))\) with
\(0\leq\eta\leq1\) and \(\eta=1\) on \([-1,1]\), and let
\[
 f_T(x,t)=g(x)\eta(t/T),\qquad u_T=u_{f_T}.
\]
By time independence, \(U_g\) is also a stationary solution of
\(\mathcal H_C U_g=0\). The difference \(w_T=u_T-U_g\) therefore solves
the homogeneous parabolic equation and is bounded by \(2\|g\|_\infty\).
It vanishes continuously on the flat boundary for \(|t|<T\), since
both solutions attain \(g\) there. The truncation argument in the
proof of Proposition~\ref{prop:transmission-limit} gives local energy
control up to this boundary portion and zero Sobolev trace.
For \(R=\sqrt T/4\), \(|t|\leq T/2\), and \(0<\lambda<R/2\),
boundary H\"older continuity gives
\[
 |w_T(\lambda,y,t)|
 \leq C\|g\|_\infty(\lambda/R)^\gamma
\]
with constants independent of \(T\) and \(y\). Indeed, the cylinder
of radius \(2R\) about \((0,y,t)\) lies within the time interval of
zero boundary trace. Odd reflection of \(w_T\) across \(\lambda=0\),
reflecting the coefficient on the other side as
\(J C(-\lambda,y)J\), \(J=\operatorname{diag}(-1,1)\), gives a
weak solution in the full cylinder. Its continuous representative
vanishes at \((0,y,t)\) by oddness. Applying the interior parabolic
H\"older estimate between \((0,y,t)\) and \((\lambda,y,t)\) gives
the stated decay. Thus, for each \(X\in H\) and \(|\tau|<1/2\),
\[
 u_T(X,T\tau)\longrightarrow U_g(X)\qquad\text{as }T\to\infty.
\]
The spatial slice at time \(T\tau\)
of the parabolic cone based at \((x,T\tau)\) is exactly the elliptic
cone based at \(x\). Taking the supremum over this slice gives
\[
 N_{\mathrm{ell}}U_g(x)\leq
 \liminf_{T\to\infty}N_*u_T(x,T\tau).
\]
Integrating over \((x,\tau)\in\mathbb R\times(-1/2,1/2)\), Fatou's
lemma and the parabolic estimate \eqref{eq:autonomous-parabolic-estimate} give
\begin{equation}\label{eq:time-averaged-estimate}
 \|N_{\mathrm{ell}}U_g\|_2^2
 \leq \liminf_{T\to\infty}
       \frac1T\|N_*u_T\|_2^2
 \leq K^2\|\eta\|_2^2\|g\|_2^2,
\end{equation}
as claimed.
\end{proof}

\begin{rem}
The argument of Lemma~\ref{lem:autonomous-transfer} also gives a
direct proof of the elliptic \(A_\infty\) conclusion in
\cite[Remark~7.6]{Periodic}. Indeed, the proof applies in
\(\R^{n+1}_+\) for every \(n\geq1\) and every \(1<q<\infty\),  as with the same boundary data \(f_T(x,t)=g(x)\eta(t/T)\), one takes
the \(q\)-th power in the Fatou argument leading to
\eqref{eq:time-averaged-estimate} and uses
\[
 \frac{1}{T}\|f_T\|_{\mathrm L^q(\R^n\times\R)}^q
 =\|\eta\|_{\mathrm L^q(\R)}^q\,
  \|g\|_{\mathrm L^q(\R^n)}^q.
\]
Thus a parabolic \(\mathrm L^q\) Dirichlet estimate for
\(\partial_t+L_C\) implies the elliptic \(\mathrm L^q\) Dirichlet
estimate for \(L_C\) at the same exponent. Now let \(C=C(X)\)
satisfy the hypotheses of
\cite[Remark~7.6]{Periodic}. Applying
\cite[Theorem~7.3 and Remark~7.5]{Periodic} to the time-independent
coefficient \(C\) gives the parabolic Dirichlet estimate for some
\(1<q<\infty\). By the preceding argument, the corresponding elliptic
estimate holds. By the elliptic characterization of the Dirichlet
estimate in terms of the Poisson kernel, recalled
in~\cite[after (1.18)]{KKPT}, the kernel belongs to
\(B_{q'}(\mathrm dx)\), where \(q'=q/(q-1)\). In particular,
\(\omega_{L_C}\in A_\infty(\mathrm dx)\).
\end{rem}

\section{The elliptic transmission problem}\label{sec:elliptic-obstruction}

We now show that the elliptic operator associated with the effective
matrix fails the required Dirichlet estimate. The change of normal
variable $(\lambda,x)\mapsto(\lambda/2,x)$ leaves the boundary
coordinate unchanged and changes only the aperture of a nontangential
cone. Indeed, with \(S=\operatorname{diag}(1/2,1)\), the transformed
matrix is \(S B(x)S^{\mathsf T}\), up to an immaterial common
constant in the elliptic weak formulation. It equals
\begin{equation}\label{eq:normalized-transmission}
 D_\kappa(x)=
 \begin{pmatrix}
  1 & \kappa\operatorname{sgn}x\\
  -\kappa\operatorname{sgn}x & 1
 \end{pmatrix},
 \qquad \kappa=\frac32.
\end{equation}
This is the elliptic transmission matrix studied by Kenig, Koch, Pipher and
Toro~\cite[Theorem~3.2.1]{KKPT}. We give a direct proof of the
obstruction, since it also exhibits a single smooth datum for which
the maximal function fails to be square integrable.

\begin{lem}\label{lem:elliptic-obstruction}
Let $\kappa>1$. There is a nonnegative $g\in C_0^\infty(\mathbb R)$
such that the bounded elliptic-measure solution $U_g$ for
$-\operatorname{div}(D_\kappa\nabla)$ satisfies
$N_{\mathrm{ell}}U_g\notin \mathrm L^2(\mathbb R)$ for every
positive cone aperture.
\end{lem}

\begin{proof}
Write $|x|+i\lambda=re^{i\theta}$, $0<\theta\leq\pi/2$, and set
\[
 W(\lambda,x)=-\operatorname{Im}(|x|+i\lambda)^{-\beta}
              =r^{-\beta}\sin(\beta\theta).
\]
For every \(\beta\in(0,1)\), the function \(W\) is harmonic in each
open quadrant and continuous across \(x=0\). To obtain a weak solution throughout \(H\), we must also match the
conormal fluxes across the interior interface \(\{x=0,\ \lambda>0\}\) as in \eqref{eq:interface-flux}. Since \(W\) is even in \(x\) and
the skew part of \(D_\kappa\) changes sign at \(x=0\), the two fluxes,
both measured in the \(e_x\)-direction, are negatives of one another.
They therefore agree precisely when the flux on the right vanishes.
A direct calculation gives
\[
 (D_\kappa\nabla W)_x\big|_{x=0+}
 =\beta\lambda^{-\beta-1}
 \bigl(\kappa\sin(\pi\beta/2)-\cos(\pi\beta/2)\bigr).
\]
Thus the transmission condition determines the exponent
\begin{equation}\label{eq:transmission-exponent}
 \beta=\frac{2}{\pi}\arctan(1/\kappa).
\end{equation}
Since \(\kappa>1\), we have \(0<\beta<1/2\). Consequently, integration by parts in the
quadrants shows that $W$ is a weak solution in the open half-plane.
Its only singularity is the boundary point $(0,0)$, and it vanishes
on the rest of $\lambda=0$.

Choose $0\leq g\leq1$ smooth and compactly supported, with $g=1$
on $[-2,2]$. Its extension $U_g$ is positive in the half-plane
and continuous up to the flat boundary. In particular, $U_g$
has a positive minimum $c$ on the closed unit semicircle. In the half-annulus \(1<r<R\), compare \(cW\) with
\(U_g+cR^{-\beta}\). On the inner semicircle, \(W\leq1\) and
\(U_g\geq c\). On the outer semicircle, \(W\leq R^{-\beta}\) and
\(U_g\geq0\), while on the flat boundary \(W=0\leq g\). The maximum
principle therefore gives
\[
 cW(\lambda,x)\leq U_g(\lambda,x)+cR^{-\beta},
 \qquad 1<r<R.
\]
Fixing \((\lambda,x)\) with \(r>1\) and letting \(R\to\infty\), we
obtain \(U_g(\lambda,x)\geq cW(\lambda,x)\). In particular, on the
interface \(x=0\), where \(r=\lambda\) and \(\theta=\pi/2\), this gives
\[
 U_g(\lambda,0)
 \geq c\sin(\pi\beta/2)\,\lambda^{-\beta},
 \qquad \lambda>1.
\]
For a cone of aperture $h>0$ based at $x$, the point
$(2|x|/h,0)$ lies in the cone whenever $x\ne0$. Consequently,
\begin{equation}\label{eq:elliptic-maximal-tail}
 N_{\mathrm{ell}}U_g(x)\geq c_h|x|^{-\beta}
 \qquad\text{for sufficiently large }|x|.
\end{equation}
Since \(0<\beta<1/2\), its square is not integrable at infinity.
\end{proof}

\begin{rem}
The interior equation does not determine the decay exponent of the
barrier as \(r^{-\beta}\sin(\beta\theta)\) is harmonic in each open
quadrant for every \(\beta>0\). It is the transmission condition at
\(x=0\) that selects the exponent. When \(\kappa=0\), the matching
condition reduces to \(\cos(\pi\beta/2)=0\), whose smallest positive
solution is \(\beta=1\). For the coefficient constructed here,
\(\kappa=3/2\), and matching the fluxes instead gives
\(\beta=(2/\pi)\arctan(2/3)<1/2\). Thus the jump in the skew part
allows a barrier that decays slowly enough to force
\(N_{\mathrm{ell}}U_g\notin\mathrm L^2(\mathbb R)\).
\end{rem}

The proof of Lemma \ref{lem:elliptic-obstruction} uses only the barrier and the maximum principle.
For the limiting elliptic operator, Axelsson's explicit formula
\cite[equation~(4)]{Axelsson} also shows how the same exponent
\(\beta\) governs the concentration of elliptic measure near the origin. The adjoint has the growing solution
$r^\beta\sin(\beta\theta)$: transposition reverses the sign of the
skew part, and changing the radial exponent from $-\beta$ to $\beta$
again gives zero flux across $x=0$. Write
\(\omega_{\mathrm{ell},D_\kappa}^{(1,0)}\) for elliptic measure at
the pole \((1,0)\). In Axelsson's formula~\cite[equation~(4)]{Axelsson},
the energy solution corresponds to the branch \(-1<\alpha<1\) of
\(\tan(\pi\alpha/2)=\kappa\). For smooth, compactly supported data,
the maximum principle bounds the energy solution and boundary regularity
gives continuous attainment of the data. Its difference from the
elliptic measure solution is therefore bounded and vanishes on the
flat boundary. Applying the boundary H\"older estimate on half-balls
and letting their radii tend to infinity shows that the two solutions
agree throughout \(H\). Here
\(\alpha=(2/\pi)\arctan\kappa=1-\beta\), so the formula gives
\[
 \frac{\mathrm d\omega_{\mathrm{ell},D_\kappa}^{(1,0)}}{\mathrm dy}(y)
 =
 \frac{\sin(\pi\beta/2)}{\pi}\,
 \frac{|y|^{\beta-1}}{1+y^2}.
\]
Thus \(\omega_{\mathrm{ell},D_\kappa}^{(1,0)}((-r,r))\) is comparable
to \(r^\beta\) as $r\downarrow0$. This explicit formula concerns the
elliptic limit. The comparison proof above uses only the bounded
solution selected by elliptic measure for continuous boundary data.

\section{Proof of the main theorem and further consequences}
\label{sec:completion}

We first show that a global parabolic \(\mathrm L^2\) Dirichlet
estimate for the coefficient constructed in
Section~\ref{sec:travelling-cell} would imply the elliptic estimate
ruled out in Section~\ref{sec:elliptic-obstruction}. The same argument
shows that the parabolic estimate still fails if the nontangential
maximal function is restricted to arbitrarily large heights. We then
prove that the adjoint equation admits no solution at bounded distance
from the Euclidean height \(\lambda\). By varying the amplitude of the travelling profile, we obtain a
counterexample for each prescribed Dirichlet exponent \(1<q<\infty\).
We then insert translates of the planar example into a periodic medium
on increasingly long intervals, spaced so that their union has density
zero about the origin. The resulting coefficient still fails the global
\(\mathrm L^2\) Dirichlet estimate. Finally, we extend the
counterexamples to higher spatial dimensions. By localizing the
boundary data in the additional tangential variables, we show that a
global Dirichlet estimate in higher dimensions would imply the
corresponding planar estimate.

\subsection{Proof of Theorem~\ref{thm:main}}
Take \(A\) as in \eqref{eq:full-travelling-matrix}. It has the
asserted symmetry, ellipticity and regularity, and the
\(A_\infty\) conclusion follows from~\cite[Theorem~1.5]{AENDirichlet}.
Assume that \eqref{eq:D2} holds for this \(A\). By
Proposition~\ref{prop:transmission-limit}, the estimate passes to
the time-independent coefficient \(B\), giving
\eqref{eq:effective-dirichlet-estimate}. Lemma~\ref{lem:autonomous-transfer}
then gives the elliptic estimate \eqref{eq:transferred-elliptic-estimate}
for \(B\).
The change of normal variable \((\lambda,x)\mapsto(\lambda/2,x)\)
leading to \eqref{eq:normalized-transmission} would then yield the
elliptic \(\mathrm L^2\) Dirichlet estimate for the operator
\[
 L_{D_{3/2}}u
 =-\operatorname{div}_X\!\bigl(D_{3/2}(x)\nabla_Xu\bigr),
\]
with the nontangential maximal function taken over cones of a fixed
positive aperture. This contradicts Lemma~\ref{lem:elliptic-obstruction}. In view of the implication from \eqref{eq:Bp} to \eqref{eq:D2},
parabolic measure for \(A\) does not belong to \(B_2\). \qed

\begin{rem}
The failure of \eqref{eq:D2} can be detected using only points at
arbitrarily large heights. Fix any \(L>0\), and let
\(N_*^{>L}\) be defined as \(N_*\) with the additional restriction
\(\lambda>L\). If \eqref{eq:D2} were true for \(A\) with
\(N_*^{>L}\) in place of \(N_*\), parabolic dilation would give the
same bound for \(A_\varepsilon\) with \(N_*^{>\varepsilon L}\).
Every fixed point of a cone has height greater than \(\varepsilon L\)
for all sufficiently small \(\varepsilon\). Local uniform convergence
in Proposition~\ref{prop:transmission-limit} and Fatou's lemma would
therefore give the \emph{full} estimate for \(B\), leading to the same
contradiction. Thus even discarding all heights below \(L\) does not
restore the estimate. This is consistent with the result of
Auscher, Egert and the author~\cite[Section~2.17]{AEN}, see Remark \ref{weightedNT-} and display \eqref{weightedNT}, where the
nontangential maximal estimate for time-dependent Hermitian
coefficients includes a weight that allows growth at large heights.
\end{rem}

\subsection{The adjoint height coordinate}
In the spatially periodic problem  analyzed in \cite{Periodic} a complete adjoint solution
\(\Phi^*=\lambda+O(1)\), with zero trace on the flat boundary, is used
to compare adjoint Green functions at large scales, see \cite{Periodic} for details.
For the coefficient constructed here, even the condition that
\(\Phi^*-\lambda\) be bounded is impossible, regardless of the
boundary trace.

\begin{cor}\label{cor:height}
For the coefficient \(A\) defined in \eqref{eq:full-travelling-matrix}
there is no weak solution of \(\cH_A^*\Phi^*=0\) in \(H\times\R\) satisfying
\(\|\Phi^*-\lambda\|_{\mathrm L^\infty(H\times\R)}<\infty\).
\end{cor}

\begin{proof}
Suppose that such a solution exists and set
\(v_\varepsilon(X,t)=\varepsilon\Phi^*(X/\varepsilon,t/\varepsilon^2)\).
Then \(v_\varepsilon\) solves the adjoint equation for \(A_\varepsilon\)
and \(\|v_\varepsilon-\lambda\|_\infty=O(\varepsilon)\). On every
compact interior cylinder the adjoint Caccioppoli inequality bounds
\(\nabla v_\varepsilon\) in \(\mathrm L^2\), including on cylinders
meeting \(x=0\). We may therefore extract a local weak limit \(J^*\)
of \(A_\varepsilon^{\mathsf T}\nabla v_\varepsilon\).
Testing the adjoint equation gives
\(-\partial_t\lambda=\operatorname{div}_X J^*\) throughout
\(H\times\mathbb R\). To identify \(J^*\), fix a compact cylinder
on one open side of the interface. The \emph{forward} corrected affine function
\(u_{\varepsilon,j}^\sigma\) in \eqref{eq:forward-corrected-coordinate}
converges uniformly to \(X_j\), since \(f_j^\sigma\) is bounded.
By periodic averaging, its flux converges weakly in \(\mathrm L^2\)
on this cylinder to \(B_\sigma e_j\).  Pairing it with the adjoint solution
\(v_\varepsilon\) as in \eqref{eq:forward-adjoint-product} gives
\(J^*_j=(B_\sigma e_j)\cdot e_\lambda\), since
\(\nabla_X\lambda=e_\lambda\). Applying this identity on both sides
gives \(J^*=B^{\mathsf T}e_\lambda\) almost everywhere. However,
\begin{equation}\label{Equalities}
 B^{\mathsf T}e_\lambda=(4,3\operatorname{sgn}x)^{\mathsf T},
 \qquad
 \operatorname{div}_X(B^{\mathsf T}e_\lambda)=6\delta_{\{x=0\}},
\end{equation}
where the  distribution acts by integration along the interface
in \((\lambda,t)\). \eqref{Equalities} contradicts \(\partial_t\lambda=0\).
\end{proof}

\subsection{Other Dirichlet exponents}
For the matrix \(A\) in Theorem~\ref{thm:main}, the transmission
exponent is \(\beta=(2/\pi)\arctan(2/3)\). The lower bound
\eqref{eq:elliptic-maximal-tail} rules out the elliptic
\(\mathrm L^q\) estimate whenever \(q\beta\leq1\), with logarithmic
divergence at equality. By the transfer argument below, the global
parabolic \(\mathrm L^q\) estimate therefore fails for this single
matrix throughout the range
\[
 1<q\leq\frac{\pi}{2\arctan(2/3)}.
\]
Varying the amplitude in the travelling cell gives the following
consequence.

\begin{cor}\label{cor:other-exponents}
For every prescribed \(1<q<\infty\) there exists a real, symmetric,
uniformly elliptic matrix \(A(x,t)\), independent of \(\lambda\),
smooth with all derivatives bounded, and periodic in time, for which
the global \(\mathrm L^q\) estimate for parabolic measure solutions
fails. The coefficient and its ellipticity constants may depend on
\(q\).
\end{cor}

\begin{proof}
Leave \(m\in(0,1)\) free in \eqref{eq:travelling-profiles} and put
\(d=(1-m^2)^{-1/2}\). In \eqref{eq:travelling-averages} the first
average becomes \(d\), and the other two remain one. Repeating the
flux computation gives
\[
 B_\sigma=\begin{pmatrix}d&\sigma(d-1)\\-\sigma(d-1)&1\end{pmatrix}.
\]
Rescaling the normal variable by \(1/\sqrt d\) gives the matrix
\(D_\kappa\) with \(\kappa=(d-1)/\sqrt d\). Hence \(\kappa\) tends
to infinity and the exponent \(\beta\) in
\eqref{eq:transmission-exponent} tends to zero as \(m\uparrow1\).
Choose \(m\) sufficiently close to one that \(\kappa>1\) and
\(q\beta\leq1\). The lower bound
\eqref{eq:elliptic-maximal-tail} in the proof of
Lemma~\ref{lem:elliptic-obstruction} then rules out the elliptic
\(\mathrm L^q\) estimate. If a global parabolic \(\mathrm L^q\) estimate held for this \(A\),
parabolic scaling would give the same estimate, with the same
constant, for every \(A_\varepsilon\). The compactness argument based
on \eqref{eq:uniform-strip-energy} is unchanged. Taking \(q\)-th
powers in the final application of Fatou's lemma in
Proposition~\ref{prop:transmission-limit} therefore gives the
parabolic \(\mathrm L^q\) estimate for \(B\). Taking \(q\)-th powers
also in the transfer argument \eqref{eq:time-averaged-estimate} then
gives the excluded elliptic \(\mathrm L^q\) estimate.
\end{proof}

\begin{rem}
Corollary~\ref{cor:other-exponents} is consistent with
\cite[Theorem~1.5]{AENDirichlet}.  For fixed dimension and ellipticity
bounds, that theorem gives a finite Dirichlet exponent for which the
estimate holds throughout the class.  In the corollary, the exponent
\(q\) is prescribed first, and the coefficient is then chosen so that
the estimate fails at that exponent.  Indeed, the tangential diagonal
entry in \eqref{eq:travelling-profiles} satisfies
\(c(0)=(1+m)^{-1}\) and \(c(\pi)=(1-m)^{-1}\).  Hence the ellipticity
bounds \(\mu_m,\Lambda_m\) of the original coefficient satisfy
\[
 \frac{\Lambda_m}{\mu_m}
 \geq \frac{c(\pi)}{c(0)}
 =\frac{1+m}{1-m}\longrightarrow\infty
 \qquad\text{as }m\uparrow1.
\]
Thus, even for smooth symmetric coefficients that are periodic in time,
the Dirichlet exponent cannot be chosen independently of the
ellipticity bounds.
\end{rem}

\subsection{Perturbations of a periodic medium on a set of density zero}
\label{subsec:density-zero}

Let \(P(x,t)=M_+(x-t)\) be the right-hand travelling medium of
Section~\ref{sec:construction}, extended to all \(x\in\R\). Since \(P\) is periodic in \(x\) and independent of \(\lambda\),
the spatially periodic theorem~\cite[Theorem~1.4 and Corollary~1.5]{Periodic}
gives the global \(\mathrm L^2\) Dirichlet estimate for the parabolic
operator with coefficient \(P\). The following corollary gives a partial
answer to the question of which perturbations of a spatially periodic
coefficient preserve this estimate. We show that the estimate can fail
even when the modified coefficient agrees with \(P\) for every \(t\)
and every \(x\) outside a set \(E\subset\R\) of zero asymptotic density,
that is,
\[
 |E\cap[-R,R]|=o(R) \qquad\text{as }R\to\infty.
\]
This condition allows \(E\) to contain arbitrarily long intervals,
as it does in the construction below.

\begin{cor}\label{cor:density-zero}
There exist an open set \(E\subset\R\) and a real, symmetric,
uniformly elliptic matrix \(\widetilde A(x,t)\), independent of
\(\lambda\), smooth with all derivatives bounded, and
\(2\pi\)-periodic in \(t\), such that
\begin{equation}\label{density}
 \widetilde A(x,t)=P(x,t)\quad (x\notin E,\ t\in\R),
 \qquad \lim_{R\to\infty}\frac{|E\cap[-R,R]|}{2R}=0,
\end{equation}
and such that the global \(\mathrm L^2\) Dirichlet estimate fails for the parabolic
measure solutions associated with \(\widetilde A\). In particular, its parabolic measure
satisfies
\[
 \omega_{\widetilde A}\in A_\infty(\mathrm dx\,\mathrm dt),\qquad \omega_{\widetilde A}\notin B_2(\mathrm dx\,\mathrm dt).
\]
\end{cor}

\begin{proof}
Let \(A\) be the coefficient of Theorem~\ref{thm:main}. Choose
\(\psi\in C_0^\infty((-2,2))\) with \(0\leq\psi\leq1\) and
\(\psi=1\) on \([-1,1]\). For \(j\geq1\), put
\(a_j=2\pi\,2^j\), \(I_j=(a_j-2j,a_j+2j)\), and set
\[
 E=\bigcup_{j\geq1} I_j,\qquad
 \widetilde A(x,t)=P(x,t)+\sum_{j\geq1}
  \psi\!\left(\frac{x-a_j}{j}\right)
  \bigl(A(x-a_j,t)-P(x,t)\bigr).
\]
The intervals \(I_j\) are pairwise disjoint. On each interval the
coefficient is a convex combination of two matrices with common
ellipticity bounds. Since \(j\geq1\), all derivatives of the cutoffs
are bounded uniformly in \(j\). This gives the asserted regularity.
If \(I_j\) meets \([-R,R]\), then \(a_j/2\leq a_j-2j\leq R\).
Summing \(|I_j|=4j\) over these indices gives
\( |E\cap[-R,R]|=O((\log R)^2)\) as \(R\to\infty\).

Suppose that the global \(\mathrm L^2\) Dirichlet estimate held for \(\widetilde A\) with constant
\(K\). By tangential translation it would then hold with the same
constant for \(A_j(x,t)=\widetilde A(a_j+x,t)\). For a fixed
\(f\in C_0^\infty(\R_x\times\R_t)\), let \(u_j\) and \(u\) be the
parabolic measure solutions in \(H\times\R\) with boundary datum
\(f\) for \(\cH_{A_j}\) and \(\cH_A\), respectively, where
\(H=\{(\lambda,x)\in\R^2:\lambda>0\}\). By construction,
\(A_j(x,t)=A(x,t)\) for \(|x|\leq j\) and all \(t\). Thus
\(w_j=u_j-u\) solves \(\cH_Aw_j=0\) in this strip, has zero trace
on its flat boundary, and satisfies
\(\|w_j\|_\infty\leq2\|f\|_\infty\). The zero Sobolev trace
follows as in the proof of Proposition~\ref{prop:transmission-limit}.
Applying the flat-boundary H\"older estimate
\cite[Lemma~2.2]{Periodic} on cylinders of radius \(j/4\) gives
\[
 |w_j(\lambda,x,t)|\leq C(\lambda/j)^\alpha\|f\|_\infty
 \qquad (|x|<j/2,\ 0<\lambda<j/8),
\]
with \(C\) and \(\alpha>0\) independent of \(j\). Consequently
\(u_j\to u\) locally uniformly. Taking the supremum over each fixed
cone and applying Fatou's lemma yields
\[
 \|N_*u\|_2^2\leq\liminf_{j\to\infty}\|N_*u_j\|_2^2
 \leq K^2\|f\|_2^2.
\]
This contradicts Theorem~\ref{thm:main}. The implication from
\(B_2\) to the global \(\mathrm L^2\) estimate rules out \(B_2\),
and \cite[Theorem~1.5]{AENDirichlet} gives \(A_\infty\).
\end{proof}

\begin{rem}
Corollary~\ref{cor:density-zero} answers the following question.
If a periodic medium satisfies the global \(\mathrm L^2\) Dirichlet
estimate, does the estimate persist when its coefficients are modified
only on a set \(E\) of tangential positions satisfying  then zero asymptotic density condition on the right in \eqref{density}? The answer is negative even for smooth, symmetric coefficients. The density condition measures the proportion of \(E\) in intervals
centred at the origin. A global Dirichlet estimate, however, must hold
with the same constant after every tangential translation. Translating
by \(a_j\) recovers the planar counterexample on \(|x|\leq j\).
\end{rem}

\subsection{Higher spatial dimensions}\label{subsec:higher-dimensions}

Let \(n\geq2\) and write \(X=(\lambda,x,z)\), where \(x\in\R\) is the
original tangential variable and \(z\in\R^{n-1}\). For the planar
matrix \(A(x,t)\) of Theorem~\ref{thm:main}, set
\[
 A^{(n)}(x,t)=
 \begin{pmatrix} A(x,t)&0\\ 0&I_{n-1}\end{pmatrix},
 \qquad \cH_{A^{(n)}}=\cH_A-\Delta_z.
\]
This matrix retains the symmetry, uniform ellipticity, smoothness and
time periodicity of \(A\).

\begin{cor}\label{cor:higher-dimensions}
In every spatial dimension \(n+1\geq3\), the global \(\mathrm L^2\)
Dirichlet estimate fails for the parabolic measure solutions associated
with \(A^{(n)}\). Its parabolic measure belongs to
\(A_\infty(\mathrm dx\,\mathrm dz\,\mathrm dt)\) and fails to belong
to \(B_2(\mathrm dx\,\mathrm dz\,\mathrm dt)\).
\end{cor}

\begin{proof}
Fix \(f\in C_0^\infty(\R_x\times\R_t)\). Let \(u_f(\lambda,x,t)\)
be the planar parabolic measure solution of \(\cH_Au_f=0\) in
\(H\times\R\) with boundary values \(u_f(0,x,t)=f(x,t)\).
Extending \(u_f\) constantly in \(z\) gives a solution of the
higher-dimensional equation whose boundary values have infinite
\(\mathrm L^2\) norm whenever \(f\ne0\). To localize these data, fix
a nonzero \(\eta\in C_0^\infty(\R^{n-1})\) and, for \(R\geq1\), set
\(F_R(x,z,t)=f(x,t)\eta(z/R)\). Let \(U_R(\lambda,x,z,t)\) be the
parabolic measure solution of \(\cH_{A^{(n)}}U_R=0\) in
\((H\times\R^{n-1})\times\R\) with boundary values
\(U_R(0,x,z,t)=F_R(x,z,t)\). In terms of the forward parabolic
measures for the two operators, we have
\[
 \begin{aligned}
  u_f(\lambda,x,t)
   &=\iint_{\R\times\R} f(y,s)\,
     \mathrm d\omega_A^{(\lambda,x,t)}(y,s),\\
  U_R(\lambda,x,z,t)
   &=\iint_{\R\times\R^{n-1}\times\R} f(y,s)\eta(w/R)\,
     \mathrm d\omega_{A^{(n)}}^{(\lambda,x,z,t)}(y,w,s).
 \end{aligned}
\]
We compare \(U_R\) with the explicit function
\(V_R(\lambda,x,z,t)=u_f(\lambda,x,t)\eta(z/R)\), which has the
same boundary values \(F_R\) and satisfies
\[
 \cH_{A^{(n)}} V_R
 =-R^{-2}u_f(\lambda,x,t)(\Delta\eta)(z/R).
\]
Choose \(t_-\) earlier than the time support of \(f\). By causality
both functions vanish for \(t\leq t_-\). Since
\(\|u_f\|_\infty\leq\|f\|_\infty\), the maximum principle on each
finite time interval starting at \(t_-\) gives
\[
 |U_R-V_R|\leq R^{-2}(t-t_-)_{+}\,\|f\|_\infty\|\Delta\eta\|_\infty.
\]

Let \(N_*^{(n)}\) denote the nontangential maximal function in the
higher-dimensional half-space with the same aperture as \(N_*\).
If \((\lambda,y,s)\in\Gamma_h(x,t)\), then
\((\lambda,y,R\zeta,s)\) belongs to the cone at \((x,R\zeta,t)\)
for every \(\zeta\in\R^{n-1}\). At this point \(U_R\) converges to
\(u_f(\lambda,y,s)\eta(\zeta)\) as \(R\to\infty\). Taking the
supremum over the planar cone gives
\[
 |\eta(\zeta)|N_*u_f(x,t)
 \leq\liminf_{R\to\infty}N_*^{(n)}U_R(x,R\zeta,t).
\]
If the higher-dimensional estimate held with constant \(K\), Fatou's
lemma and the change of variables \(z=R\zeta\) would give
\[
 \|\eta\|_2^2\|N_*u_f\|_2^2
 \leq\liminf_{R\to\infty}R^{-(n-1)}\|N_*^{(n)}U_R\|_2^2
 \leq K^2\|\eta\|_2^2\|f\|_2^2.
\]
Cancelling \(\|\eta\|_2^2\) gives the planar estimate excluded by
Theorem~\ref{thm:main}. The implication from \(B_2\) to the global
\(\mathrm L^2\) estimate thus rules out \(B_2\), while
\cite[Theorem~1.5]{AENDirichlet} gives the \(A_\infty\) assertion.
\end{proof}

\begin{rem} Taking \(q\)-th powers in the same argument extends
Corollary~\ref{cor:other-exponents} to every spatial dimension
\(n+1\geq3\). 
\end{rem}

\medskip
\noindent
{\bf Conflict of interest.}
The author states that there is no conflict of interest.

\medskip
\noindent
{\bf Data availability.}
Data sharing is not applicable to this article as no datasets
were generated or analysed during the current study.

\medskip
\noindent
\textbf{Declaration on the use of generative AI.}
The author conceived the ideas underlying the main results before drafting
the manuscript. The author used ChatGPT (OpenAI) during the final
revisions to edit the language, refine the \LaTeX{} formatting, and to  check notation, cross-references, consistency between statements, and to validate calculations. The mathematical
arguments, results, and conclusions are the author's own, except for subsection \ref{subsec:density-zero} which was developed in communication with ChatGPT.  The author takes
full responsibility for the content of the manuscript.

\end{document}